\documentclass[12pt,fleqn]{article}

\usepackage{amsmath,epic,amssymb}
\usepackage{amsthm,amsfonts,amscd,epsfig}
\usepackage[dvipsnames]{xcolor}
\usepackage[normalem]{ulem}
\newtheorem{theorem}{Theorem}[section]
\newtheorem{lemma}[theorem]{Lemma}
\newtheorem{remark}[theorem]{Remark}
\newtheorem{proposition}[theorem]{Proposition}
\newtheorem{corollary}[theorem]{Corollary}
\newtheorem{definition}[theorem]{Definition}
\newtheorem{example}[theorem]{Example}

\newcount\refno
\newcommand\be{\begin{equation}}
\newcommand\ee{\end{equation}}
\newcommand\bn{\begin{eqnarray}}
\newcommand\en{\end{eqnarray}}
\newcommand\bns{\begin{eqnarray*}}
\newcommand\ens{\end{eqnarray*}}
\newcommand\bd{\begin{definition}}
\newcommand\ed{\end{definition}}
\newcommand\br{\begin{remark}}
\newcommand\er{\end{remark}}
\newcommand\bt{\begin{theorem}}
\newcommand\et{\end{theorem}}
\newcommand\bp{\begin{proposition}}
\newcommand\ep{\end{proposition}}
\newcommand\bc{\begin{corollary}}
\newcommand\ec{\end{corollary}}
\newcommand\bl{\begin{lemma}}
\newcommand\el{\end{lemma}}
\newcommand\pf{\begin{proof}}
\newcommand\bC{{\mathbb C}}
\newcommand\bK{{\mathbb K}}

\newcommand\cM{{\cal M}}
\newcommand\cR{{\cal R}}

\newcommand{\F}{\mbox{$\mathcal{F}$}}

\makeindex

\allowdisplaybreaks

\begin{document}
\title{Multiple Riordan Group Involutions and Multiple Almost-Riordan Group Involutions}
\author{Tian-Xiao He$^1$ and Roksana Slowik$^2$\\
{\small $^1$ Department of Mathematics, Illinois Wesleyan University}\\
{\small Bloomington, Illinois 61702-2900, USA}\\
{\small $^2$Faculty of Applied Mathematics, Silesian University of Technology}\\
{\small Kaszubska 23, Gliwice 44100, Poland}}
\date{}

\maketitle

\begin{abstract}

In this paper, we study involutions and pseudo-involutions in the multiple Riordan group and their connections with multiple
almost-Riordan arrays. We characterize multiple Riordan involutions in terms of the compositional properties of their generating
functions, distinguishing diagonal and non-diagonal cases. We introduce pseudo-involutions in the multiple Riordan group and
investigate their structural properties, conjugacy, and palindromic products, with particular attention to the role of the parity of
the number of component generating functions.

We further establish criteria for involutions and pseudo-involutions in the multiple almost-Riordan group by relating them to the
corresponding multiple Riordan arrays and functional equations. Special attention is given to Bell-type arrays, and the classical
results for ordinary Riordan and almost-Riordan arrays are recovered as special cases. Finally, we show that every multiple 
Riordan involution is conjugate, in the multiple Riordan group, to the diagonal involution formed by its leading coefficients.


\end{abstract}

%%%%%%%%%%%%%%%%%%%%%%%%%%%%%%%%%%%%%%%%%%%%%%%%%%%%%%%%%%%%%%%%%%%%%%
%\setcounter{page}{1}
\pagestyle{myheadings}
\markboth{T.X. He and R. Slowik}
{Involutions and pseudo-involutions in $\cal M\cal R$ and $\mathcal{M} a\mathcal{R}$}

\section{Introduction}

The Riordan arrays (or Riordan matrices) are infinite, lower triangular matrices defined by the generating function of their columns. With the matrix multiplication, the set of all Riordan arrays form a group, called {\em the Riordan group} (see Shapiro, Getu, Woan and Woodson \cite{SGWW}). If ${\mathcal F}$ denotes the set of formal power series ring ${{\mathbb K}}[\![$$t$$]\!]$, where ${{\mathbb K}}$ is the field ${{\mathbb R}}$ or ${{\mathbb C}}$, then the \emph{order} of $f(t)  \in {\mathcal F}$, $f(t) =\sum_{k=0}^\infty f_kt^k$ ($f_k\in {{\mathbb K}}$), is the minimal number $r\in{{\mathbb N}}$ such that $f_r \neq 0$, where ${{\mathbb N}}=\{0,1,2\ldots\}$ is the set of all natural numbers. By ${\mathcal F}_r$ we mean the set of formal power series of order $r$. Let $g(t) \in {\mathcal F}_0$ and $f(t) \in {\mathcal F}_1$; the pair $(g,\,f )$ defines the {\em (proper) Riordan array} $R=(d_{n,k})_{n,k\in {{\mathbb N}}}=(g, f)$ such that

\begin{equation}
d_{n,k} = [t^n]g(t) f(t)^k
\end{equation}

This condition means that $g f^k$ is the generating function of the $k$th column of $(g,f)$, and therefore
\begin{equation}
(g,f):=(g,gf,gf^2,gf^3,\ldots),
\end{equation}
where $g$, $gf$, $gf^2$, $gf^3$, $\ldots$ are the generating functions of the $0$th, $1$st, $2$nd, $3$rd, $\ldots$, columns of the matrix $(g,f)$, respectively. This means that generating function of each column of a Riordan array is a result multiplying the previous one by $f$. This action may be generalized by introducing more factors \cite{He_2025}. Let $\ell\in\mathbb N$ and we always assume that $g(t)=\sum_{k=0}^\infty g_{\ell k}t^{\ell k}$, $f_i(t)=\sum_{k=0}^\infty f_{i,\ell k}t^{\ell k +1}$ are defined over $\mathbb C$. The multiple Riordan array $R$ is defined in terms of generating functions of the columns as follows
$$
R=\left(g,gf_1,gf_1f_2,..., gf_1f_2\cdots f_\ell, gf_1f_2\cdots f_\ell f_1, gf_1f_2\cdots f_\ell f_1f_2,...\right),
$$
that is
$$
r_{nk}=[t^n]gf_1^{\lfloor\frac{k+\ell-1}{\ell}\rfloor}f_2^{\lfloor\frac{k+\ell-2}{\ell}\rfloor}\cdots f_\ell^{\lfloor\frac{k}{\ell}\rfloor}.
$$

The multiplication of two multiple Riordan arrays is then given by the formula

\begin{align}
\label{eq:multipl}
&(g;f_1,f_2,...,f_\ell)(d;h_1,h_2,...,h_\ell)\nonumber\\
=&\left(gd(h);\frac{f_1}{h}h_1(h),\frac{f_2}{h}h_2(h),\ldots,\frac{f_\ell}{h}h_\ell(h)\right),
\end{align}
where $h=\sqrt[\ell]{f_1\cdots f_\ell}$.
Hence, we have

\begin{equation}\label{2.0}
(g;f_1,f_2,\ldots, f_\ell)^{-1}=\left(\frac{1}{g(\overline{h})};\frac{t\overline{h}}{f_1(\overline{h})},
\frac{t\overline{h}}{f_2(\overline{h})},\ldots, \frac{t\overline{h}}{f_\ell(\overline{h})}\right).
\end{equation}

The presence of $\sqrt[\ell]{ }$ may seem a little bit inconvenient. In order to ensure the existence of this root, we will consider our group and series defined over $\bC$. From $(\ref{eq:multipl})$ it follows that although $\sqrt[\ell]{f}$ is not uniquely defined, whichever branch of $f$ we decide to consider, the result of multiplication will be the same (more information about the complex branches can be found in \cite{Ah,CB}). Thus, in further investigation we will always choose the one that seems to be most convenient. In particular, by $\sqrt[\ell]{1}$ we will mean $1$, whereas by $\sqrt[\ell]{-1}$ we will mean $-1$ if $\ell$ is odd and $e^{\frac{i\pi}{\ell}}$ (that is primitive complex root of $-1$) if $\ell$ is even. More precisely, we give the following proposition on the existence of $(f_1f_2\cdots f_\ell)^{1/\ell}$:

First, since we are working in the field of complex numbers ${\bC}$, the characteristic is $0$. This ensures that any positive integer $\ell$ is invertible and that every non-zero complex number has an
$\ell$th root in ${\bC}$.

\begin{proposition}\label{pro:1-0}
Let $f_1, f_2, \dots, f_\ell$, $f_i(t)=\sum_{k=0}^\infty f_{i,\ell k}t^{\ell k +1}$, be formal power series in the ring ${\bC}[[t]]$ such that for each $i \in \{1, \dots, \ell\}$, the following conditions hold: $f_{i, 0}\not=0$. Then for any integer $\ell \geq 1$, there exists a formal power series $h \in {\bC}[[t]]$ such that:
\[
h^\ell = \prod_{i=1}^{\ell} f_i \in \F_1.
\]
Hence, $h$ has a compositional inverse denoted by $\bar h$.
\end{proposition}

\begin{proof}
Since $f_i(0)=0$ and $f'_i(0) \neq 0$ for each $i \in \{1, \dots, \ell\}$, every $f_i(t)$ can be factored in $\mathbb{C}[[t]]$ as:
\[
f_i(t) = t \cdot g_i(t), \quad \text{where } g_i(t)=\sum_{k=0}^\infty f_{i,\ell k}t^{\ell k}, \,\, g_i(0) = f'_i(0) \neq 0.
\]
Let $P(t) = \prod_{i=1}^{\ell} f_i(t)=h(t)^\ell$. Substituting the factored form of each $f_i(t)$ into the product yields:
\[
P(t) = \prod_{i=1}^{\ell} (t \cdot g_i(t)) = t^\ell \prod_{i=1}^{\ell} g_i(t).
\]
Define $G(t) = \prod_{i=1}^{\ell} g_i(t)$. Note that $G(0) = \prod_{i=1}^{\ell} g_i(0) = \prod_{i=1}^{\ell} f'_i(0)$. Since each $f'_i(0) \neq 0$, it follows that $G(0) \neq 0$.

We seek $h(t) \in \mathbb{C}[[t]]$ such that $h(t)^\ell = t^\ell G(t)$, which implies $h(t) = t [G(t)]^{1/\ell}$. In the ring of formal power series over $\mathbb{C}$, a series $S(t)$ has an $\ell$-th root if and only if its constant term $S(0)$ has an $\ell$-th root in $\mathbb{C}$. Because $\mathbb{C}$ is algebraically closed and $G(0) \neq 0$, there exists $\alpha \in \mathbb{C}$ such that $\alpha^\ell = G(0)$. We can then define:
\[
h(t) = t \cdot \alpha \left( 1 + \frac{G(t) - G(0)}{G(0)} \right)^{1/\ell}=\alpha t\sum_{k=0}^\infty\binom{1/\ell}{k}\left(V(t^\ell)\right)^k,
\]
where $V(t^\ell)=(G(t)-G(0))/G(0)$. The term in the parentheses is of the form $1 + u(t)$ where $u(0) = 0$. Thus, the formal binomial expansion:
\[
(1 + u(t))^{1/\ell} = \sum_{n=0}^{\infty} \binom{1/\ell}{n} (u(t))^n
\]
is a well-defined formal power series in $\mathbb{C}[[t]]$. Consequently, $h(t)$ exists.

To show that $h(t)$ has a compositional inverse $\bar{h}(t)$, we check the standard criteria for elements in the substitution group $\mathcal{F}_1$:
\begin{enumerate}
    \item $h(0) = 0 \cdot [G(0)]^{1/\ell} = 0$.
    \item $h'(0) = [h(t)/t]|_{t=0} = [G(0)]^{1/\ell} = \alpha \neq 0$.
\end{enumerate}
Since $h(0)=0$ and $h'(0) \neq 0$, the inverse $\bar{h}$ exists such that $h(\bar{h}(t)) = \bar{h}(h(t)) = t$.
\end{proof}

Proposition \ref{pro:1-0} holds for arbitrary series $f_i$ from $\bC[[t]]$ satisfying conditions $f_i(0)=0$, $f'_i(0)\neq 0$. From the above proof of Proposition \ref{pro:1-0}, we have
\[
h(t)=\alpha t\sum_{k=0}^\infty\binom{1/\ell}{k}\left(V(t^\ell)\right)^k,
\]
and the following corollary.

\begin{corollary}
\label{cor:h_powers_l}
For formal power series $f_1(t)$, $f_2(t)$, $\ldots$, $f_\ell(t)\in\bC[[t]]$ of the form $f_i(t)=\sum_{k=0}^\infty f_{i,\ell k}t^{1+\ell k}$, the series $h(t)\in\bC[[t]]$ defined as in Prop.~\ref{pro:1-0} is of the form $h(t)=\sum_{k=0}^\infty h_{\ell k}t^{1+\ell k}$.
\end{corollary}

The collection of all multiple Riordan arrays forms a group under the multiplication defined by \eqref{eq:multipl} and is called the multiple Riordan group, which is  denoted by ${\cal M}\cal {R}$.

The special cases are double Riordan group \cite{DSW,SSBCHW} and the triple Riordan group \cite{Ba}.

Let us denote by $\F_k$ the set of all formal power series of the form $\sum_{n=k}^\infty a_nt^n$ with $a_k\neq 0$.

\begin{definition}\label{def:1.3}\cite{Barry16}
Let $d, g\in \F_0$ with $d(0), g(0)=1$ and $f\in \F_1$ with $f'(0)=1$. We call the following matrix an almost-Riordan array with respect to $d,g,$ and $f$ and denote it by $(d|\,g,f)$:

\begin{equation}\label{1.13}
(d|\,g,f)=(d, tg, tgf, tgf^2,\ldots),
\end{equation}
where $d$, $tg$, $tgf$, $tgf^2$, $\ldots$ are the generating functions of the $0$th, $1$st, $2$nd, $3$rd, $\ldots$, columns of the matrix $(d|\,g,f)$, respectively.
\end{definition}

It is clear that $(d|\,g,f)$ can be written as
\begin{equation}\label{1.14}
(d|\,g,f)=\left( \begin{matrix} d(0) & 0\\ (d-d(0))/t & (g,f) \end{matrix}\right),
\end{equation}
where $(g,f)=(g,gf, gf^2,\ldots)$, a Riordan array. Particularly, if $d=g$ and $f=t$, then the almost-Riordan array $(d|\,g,f)$ reduces to the Appell-type Riordan array $(g, t)$.

Barry, Pantelidis, and one of the authors \cite{BHP} presented the following analogy for the almost-Riordan arrays.

\begin{theorem}\label{thm:2.3}\cite{BHP}
The set of all almost-Riordan arrays defined by \eqref{1.13} forms a group, denoted by $a{\cR}$, with respect to the multiplication defined by
\begin{equation}\label{1.15}
(a|\,g,f)(b|\,d,h)=\left( \left. a+\frac{tg}{f}(b(f)-1)\right |\,gd(f), h(f)\right),
\end{equation}
where $a, g, b, d\in \F_0$ with $a(0), g(0), b(0), d(0)=1$ and $f, h\in \F_1$ with $f'(0)=1$ and $h'(0)=1$, respectively, and $(a|\,g,f)$ and $(b|\,d,h)$ are the almost-Riordan arrays defined by \eqref{1.13} or \eqref{1.14}.
\end{theorem}

In \cite{H6}, the multiple almost-Riordan arrays and their multiplication operation are defined as follows.

\begin{definition}\label{def:6.1}(\cite{H6})
Let $a,g\in {\mathbb K}[[t^\ell]]$ with $a(t)=\sum_{k\geq 0}a_{\ell k}t^{\ell k}$, $g(t)=\sum_{k\geq 0} g_{\ell k}t^{\ell k}$ and $f_j\in t{\mathbb K}[[t^\ell]]$ with $f_j(t)=\sum_{k\geq 0} f_{j, \ell k+1}$ $t^{\ell k+1}$, $j=1,2,\ldots, \ell$. Then the multiple almost-Riordan matrix in terms of  $a(t)$, $g(t)$, $f_i(t)$, $i=1,\ldots, \ell$, denoted by $(a|g; f_{1}, f_{2}, \ldots, f_\ell)$, is defined by the generating function of its columns as

\begin{align}\label{6.1}
&(a|g;f_1,f_2,\ldots, f_\ell)=(d_{n,k})_{n,k\geq 0}\nonumber\\
=&(a, tg, tgf_1, tgf_1f_2, \ldots, tgf_1f_2\cdots f_\ell, tg f_1^2f_2\cdots f_\ell, tg f_1^2f_2^2\cdots f_\ell,\ldots),
\end{align}
where

\begin{align}\label{6.2}
&d_{n,0}=[t^n] a(t)=\left\{ \begin{array}{ll} a_{\ell k} &\mbox{if $n=\ell k$}\\
0 &\mbox{if $n\not= \ell k$}\end{array}\right.\nonumber\\
&d_{n,k}=[t^{n-1}]g f_1^{\lfloor \frac{k+\ell -2}{\ell}\rfloor}f_2^{\lfloor \frac{k+\ell -3}{\ell}\rfloor}\cdots f_\ell^{\lfloor \frac{k-1}{\ell}\rfloor}.
\end{align}
\end{definition}

\begin{theorem}\label{thm:H6mult}(\cite{H6})
Let $(a|g;f_1,f_2,\ldots, f_\ell)$ and $(c|d;h_1,h_2,\ldots, h_\ell)$ be two multiple almost-Riordan arrays, where $a$ and $c$ are formal power series in ${\bK}[[t^\ell]]$, $a=\sum_{k\geq 0} a_{\ell k} t^{\ell k}$ and $c=\sum_{k\geq 0} c_{\ell k}t^{\ell k}$, and
$f_j, h_j\in t{\bK}[[t^\ell]]$, $j=1,2,\ldots, \ell$. Then

\begin{align}\label{3.6}
&(a|g;f_1,f_2,\ldots, f_\ell)(c|d;h_1,h_2,\ldots, h_\ell)\nonumber\\
=&\left( c_0a+\frac{tg}{f_\ell}(c(h)-c_0)|\,gd(h),  \frac{f_1}{h}h_1(h), \frac{f_2}{h}h_2(h),
\ldots, \frac{f_\ell}{h}h_\ell (h)\right),
\end{align}
and

\begin{align}\label{3.7}
&(a|g;f_1,f_2,\ldots, f_\ell)^{-1}\nonumber\\
=&\left( \frac{1}{a_0}+\frac{f_\ell(\overline{h})}{a_0\overline{h}g(\overline{h})}(a_0-a(\overline{h}))| \frac{1}{g(\overline{h})};
\overline{h}\frac{t}{f_1(\overline{h})},\overline{h}\frac{t}{f_2(\overline{h})}, \ldots, \overline{h}\frac{t}{f_\ell (\overline{h})}\right),
\end{align}
where $a_0\not= 0$ because $a\in \F_0$, and $\overline{h}$ is the compositional inverse of $h=\sqrt[\ell]{f_1f_2\cdots f_\ell}$.
\end{theorem}

From now on, for any multiple almost-Riordan array $(a|g;f_1,f_2,\ldots, f_\ell)$, we always assume $a,g\in\F_0\cap {\bK}[[t^\ell]]$ and $f_1,f_2,\ldots, f_\ell\in\F_1\cap t{\bK}[[t^\ell]]$, namely,

\begin{align*}
&a(t)=\sum_{k\geq 0}a_{\ell k}t^{\ell k},\quad g(t)=\sum_{k\geq 0} g_{\ell k}t^{\ell k},\quad \mbox{and}\\
&f_j(t)=\sum_{k\geq 0} f_{j,\ell k+1}t^{\ell k+1},\quad j=1,2,\ldots, \ell.
\end{align*}

\begin{theorem}\label{thm:3.4}(\cite{H6})
The set of all multiple almost-Riordan arrays $(a|g;f_1,f_2,\ldots, f_\ell)$ with $a,g\in \F_0\cap {\bK}[[t^\ell]]$ and $f_1,f_2, \ldots, f_\ell\in \F_1\cap t{\bK}[[t^\ell]]$ forms a group called the multiple almost-Riordan group and denoted by ${\cM}a{\cR}$ under the multiplication operator defined by \eqref{3.6} with the identity $(1|1;t,t, \ldots, t)$.
\end{theorem}

Sequence characterization of multiple almost-Riordan arrays, algebraic properties of multiple  almost-Riordan arrays, and the compressed multiple almost-Riordan arrays can be found in \cite{H6}. The case and
the corresponding properties of double almost-Riordan arrays case can be found in \cite{H7, H8}.

It is clear that $(a|\,g;f_1,f_2\ldots, f_\ell)$ can be written as

\be\label{1.14m}
(a|\,g;f_1,f_2,\ldots, f_\ell)=\left[ \begin{matrix} a(0) & 0\\ (a-a(0))/t & (g;f_1,f_2,\ldots, f_\ell) \end{matrix}\right],
\ee
where $(g;f_1,f_2,\ldots, f_\ell)$ is the corresponding multiple Riordan array. Particularly, if $a=g$ and $f_j=t$, $j=1,2,\ldots, \ell$, then the almost-Riordan array $(a|\,g;f_1,\ldots, f_\ell)$ reduces to the Appell-type Riordan array $(g, t)$.

In addition, the groups ${\cM}{\cR}$ and ${\cM}a{\cR}$ possess the factorizations (semidirect product decompositions)

\begin{equation}
\label{eq:fact_g}
\left(g;f_1,\ldots,f_\ell\right)=\left(g;t,\ldots,t\right)\left(1;f_1,\ldots,f_\ell\right)
\end{equation}
and

\begin{equation}
\label{eq:fact_g-2}
\left(a|\,g;f_1,\ldots,f_\ell\right)=\left(a|\,g;t,\ldots,t\right)\left(1|\,1;f_1,\ldots,f_\ell\right)
\end{equation}
respectively.

In the next section, we study involutions in the multiple Riordan group. Section~3 deals with their conjugacy, Section~4 with pseudo-involutions in the multiple Riordan group, and Section~5 with involutions and pseudo-involutions in the multiple almost-Riordan group.

%%%%%%%%%%%%%%%%%%%%%%%%%%%%%%%%%%%%%

\section{Involutions of the multiple Riordan group}

We start from the following observation.

\begin{proposition}
If Riordan array $\left(g,f\right)$ is an involution in $\cR$, then multiple Riordan array $\left(g;f,f,\ldots,f\right)$ is an involution in $\cM\cR$, where $f(t)=\sum_{k=0}^\infty f_{\ell k}t^{\ell k+1}$. If $\left(g;f_1,\ldots,f_\ell\right)$ is an involution, then for any permutation $\sigma$ the array $\left(g;f_{\sigma(1)},\ldots,f_{\sigma(\ell)}\right)$ is an involution as well.
\end{proposition}

Clearly, every diagonal multiple Riordan array of the form
$$
\left(\delta_0;\delta_1t,\delta_2t,\ldots,\delta_\ell t\right),
\quad
\delta_i\in\left\{\pm 1\right\}
$$
is an involution.
\par
Since every conjugate of an involution, is an involution as well, we have

\begin{theorem}
\label{thm:diag_con_inv}
Let $(g;f_1,\ldots, f_\ell)$ be a multiple Riordan array. Then for every sequence $(\delta_i)_{i=0}^\ell$ with $\delta_i\in\left\{\pm 1\right\}$, the multiple Riordan array

\begin{equation}\label{Inv}
R=\left( \frac{\delta_0g(\delta \overline{h})}{g(\overline{h})}; \frac{\delta_1 t}{\delta}\frac{f_1(\delta \overline{h})}{f_1(\overline{h})},\ldots, \frac{\delta_\ell t}{\delta}\frac{f_\ell (\delta \overline{h})}{f_\ell(\overline{h})}\right)
\end{equation}
is an involution, where $\delta=\sqrt[\ell]{\prod_{i=1}^\ell\delta_i}$ and $\overline{h}$ is the compositional inverse of $h=\sqrt[\ell]{\prod^\ell_{i=1}f_i}$.

Particularly, for $(g; f_1,\ldots, f_\ell)=(g; t, \ldots, t)$, the multiple Riordan array
\begin{equation}\label{2.1}
\hat R=\left(\delta_0\frac{g\left(\delta t\right)}{g(t)};\delta_1t,\ldots,\delta_\ell t\right)
\end{equation}
is an involution.

Moreover, if $\prod_{i=1}^\ell\delta_i=1$ (i.e.\ $\delta=1$), then Eq.~$(\ref{Inv})$ reduces (back) to the diagonal array 

\begin{equation}\label{Inv-2}
(\delta_0;\delta_1t,\delta_2t,\ldots,\delta_{\ell}t).
\end{equation}
\end{theorem}

\begin{proof}
Denote $\delta=\sqrt[\ell]{\prod_{i=1}^\ell \delta_i}$ and $h=\sqrt[\ell]{f_1f_2\cdots f_\ell}$.
From \eqref{eq:multipl} and \eqref{2.0} we have

\begin{align*}
&(g;f_1,f_2,\ldots, f_\ell)^{-1}\left(\delta_0;\delta_1t,\delta_2t,\ldots,\delta_\ell t\right)
(g;f_1,f_2,\ldots, f_\ell)\\
=&\left(\frac{1}{g(\overline{h})};\frac{t\overline{h}}{f_1(\overline{h})},
\ldots, \frac{t\overline{h}}{f_\ell(\overline{h})}\right)\left(\delta_0g(\delta t); \frac{\delta_1}{\delta}f_1(\delta t),\ldots, \frac{\delta_\ell}{\delta}f_\ell(\delta t)\right),
\end{align*}
where $\overline{h}$ is the compositional inverse of $h$. The last multiplication gives  \eqref{Inv} by applying \eqref{eq:multipl} and noting

\[
\sqrt[\ell]{\prod_{i=1}^\ell \frac{t\overline{h}}{f_i(\overline{h})}}=\overline{h}.
\]
If $f_i(t)=t$ for $i=1,2,\ldots, \ell$, \eqref{Inv} derives \eqref{2.1}.

If $\prod_{i=1}^\ell\delta_i=1$, then $\delta^\ell=1$ and

\[
f_i(\delta\bar h)=\delta\bar h\sum_{k=0}^\infty f_{i,\ell k}(\delta\bar h)^{k\ell}=\delta\bar h\sum_{k=0}^\infty f_{i,\ell k}(\bar h)^{\ell k}=\delta f_i(\bar h),
\]
and similarly for $g$, so involution Eq.~$(\ref{Inv})$ reduces (back) to the diagonal array
\eqref{Inv-2}.
\end{proof}

Note that taking the opposite values of $\delta_0$ with the same values of the other parameters $\delta_i$, that is

\[
\begin{array}{l}
\displaystyle\left(\frac{-\delta_0g(\delta \overline{h})}{g(\overline{h})}; \frac{\delta_1 t}{\delta}\frac{f_1(\delta \overline{h})}{f_1(\overline{h})},\ldots, \frac{\delta_\ell t}{\delta}\frac{f_\ell (\delta \overline{h})}{f_\ell(\overline{h})}\right)\\
=
\displaystyle\left(-1;t,\ldots,t\right)\left(\frac{\delta_0g(\delta \overline{h})}{g(\overline{h})}; \frac{\delta_1 t}{\delta}\frac{f_1(\delta \overline{h})}{f_1(\overline{h})},\ldots, \frac{\delta_\ell t}{\delta}\frac{f_\ell (\delta \overline{h})}{f_\ell(\overline{h})}\right)
=-R,\\
\end{array}
\]
 we result in obtaining the opposite arrays.

\begin{example}\label{ex:1}
Let $\ell=3$, $g(t)=1+t^3$ and $f_i(t)=t$. Then, from Theorem \ref{thm:diag_con_inv} we obtain the following involutions:

\begin{align*}
R_1=&\left(\frac{1-t^3}{1+t^3}; t,-t,t\right)\\
=&\begin{bmatrix}
1&&&&&&&&\\
0&1&&&&&&&\\
0&0&-1&&&&&&\\
-2&0&0&-1&&&&&\\
0&-2&0&0&-1&&&&\\
0&0&2&0&0&1&&&\\
2&0&0&2&0&0&1&&\\
0&2&0&0&2&0&0&1&\\
\vdots&&&&&&&\ddots\\
\end{bmatrix}\quad
\textrm{for } \delta_0=1,\;\delta_1=1,\;\delta_2=-1\;\delta_3=1,
\end{align*}

\begin{align*}
R_2=&\left(\frac{1-t^3}{1+t^3}; -t,t,t\right)\\
=&\begin{bmatrix}
1&&&&&&&&\\
0&-1&&&&&&&\\
0&0&-1&&&&&&\\
-2&0&0&-1&&&&&\\
0&2&0&0&1&&&&\\
0&0&2&0&0&1&&&\\
2&0&0&2&0&0&1&&\\
0&-2&0&0&-2&0&0&-1&\\
\vdots&&&&&&&\ddots\\
\end{bmatrix}\quad
\textrm{for } \delta_0=1,\;\delta_1=-1,\;\delta_2=1\;\delta_3=1,
\end{align*}

\begin{align*}
R_3=&\left(\frac{1-t^3}{1+t^3}; t,t,-t\right)\\
=&\begin{bmatrix}
1&&&&&&&&\\
0&1&&&&&&&\\
0&0&1&&&&&&\\
-2&0&0&-1&&&&&\\
0&-2&0&0&-1&&&&\\
0&0&-2&0&0&-1&&&\\
2&0&0&2&0&0&1&&\\
0&2&0&0&2&0&0&1&\\
\vdots&&&&&&&\ddots\\
\end{bmatrix}\quad
\textrm{for } \delta_0=1,\;\delta_1=1,\;\delta_2=1\;\delta_3=-1.
\end{align*}
\end{example}

Clearly, if $\prod_{i=1}^\ell\delta_i$ is equal to $1$, then the obtained array coincides with the original one. Yet, otherwise, i.e. when $\prod_{i=1}^\ell\delta_i=-1$, we obtain quite a different array. 

Moreover, as we have seen in the above example (and, by the corrected Theorem~\ref{thm:diag_con_inv}, for every $\ell$, odd or even), involution Eq.~$(\ref{Inv})$ is not (necessarily) diagonal. Let us provide some more examples like that.

\begin{example}
For $\ell=3$, $\delta=-1$, and series $f_1(t)$, $f_2(t)$, $f_3(t)$ such that $f_1(t)f_2(t)f_3(t)=\frac 1{a^3}t^3$ with $a>0$ fixed, we obtain a family of involutions
$$
R=\pm\left(\frac{g(-at)}{g(at)};-\delta_1t\frac{f_1(-at)}{f_1(at)},-\delta_2t\frac{f_2(-at)}{f_2(at)},-\frac 1{\delta_1\delta_2}t\frac{f_1(at)f_2(at)}{f_1(-at)f_2(-at)}\right).
$$
For instance for $a=2$, $g(t)=\frac 1{1-t^3}$, $f_1(t)=\frac t{1+2t^3}$, $f_2(t)=\frac t{1-3t^3}$, we obtain the following arrays
\[
\begin{array}{l}
\displaystyle\pm\left(\frac{1-8t^3}{1+8t^3};-\frac{t(1+16t^3)}{1-16t^3},\frac{t(1-24t^3)}{1+24t^3},\frac{t(1-16t^3)(1+24t^3)}{(1+16t^3)(1-24t^3)}\right)\\
=
\pm\begin{bmatrix}
1&&&&&&&&\\
0&-1&&&&&&&\\
0&0&-1&&&&&&\\
-16&0&0&-1&&&&&\\
0&-16&0&0&1&&&&\\
0&0&32&0&0&1&&&\\
128&0&0&16&0&0&1&&\\
0&-128&0&0&16&0&0&-1&\\
\vdots&&&&&&&&\ddots\\
\end{bmatrix},
\quad\textrm{for } \delta_1=-1,\;\delta_2=1,\;\delta_3=1,
\\
\end{array}
\]
and
\[
\pm\left(\frac{1-8t^3}{1+8t^3};\frac{t(1+16t^3)}{1-16t^3},-\frac{t(1-24t^3)}{1+24t^3},\frac{t(1-16t^3)(1+24t^3)}{(1+16t^3)(1-24t^3)}\right)
\quad\textrm{for } \delta_1=1,\;\delta_2=-1,\;\delta_3=1,
\]
\[
\pm\left(\frac{1-8t^3}{1+8t^3};\frac{t(1+16t^3)}{1-16t^3},\frac{t(1-24t^3)}{1+24t^3},-\frac{t(1-16t^3)(1+24t^3)}{(1+16t^3)(1-24t^3)}\right)
\quad\textrm{for } \delta_1=1,\;\delta_2=1,\;\delta_3=-1,
\]
\[
\pm\left(\frac{1-8t^3}{1+8t^3};-\frac{t(1+16t^3)}{1-16t^3},-\frac{t(1-24t^3)}{1+24t^3},-\frac{t(1-16t^3)(1+24t^3)}{(1+16t^3)(1-24t^3)}\right)
\quad\textrm{for } \delta_1=-1,\;\delta_2=-1,\;\delta_3=-1.
\]
\end{example}

Let us now discuss some more general properties of multiple Riordan involutions. It can be observed that if $R=\left(g;f_1,\ldots,f_\ell\right)$ is a multiple Riordan involution, then the matrix $(g,f_i)$ does not have to be one. For instance, for the involution
$$
\left(\frac{1-8t^3}{1+8t^3};-\frac{t(1+16t^3)}{1-16t^3},\frac{t(1-24t^3)}{1+24t^3},\frac{t(1-16t^3)(1+24t^3)}{(1+16t^3)(1-24t^3)}\right)
$$
appearing in the previous example, the matrix $\left(\frac{1-8t^3}{1+8t^3};-\frac{t(1+16t^3)}{1-16t^3}\right)$ is not an involution\footnote{In particular, $f_1\left(f_1(t)\right)=t-3072t^7-147456t^{10}-\cdots\neq t$}. Yet, some other property is hidden here.

\begin{proposition}\label{pro:3}
If a multiple Riordan array $(g;f_1,f_2,\ldots, f_\ell)$ is an involution, then $h=\sqrt[\ell]{f_1f_2\cdots f_\ell}$ has a finite order in the group $\mathcal F_1$, and the compositional order of $h$ divides $2\ell$, i.e., $ord(h)| 2\ell$ (cf. Proposition \ref{pro:1-0}), whereas $g$ satisfies $g\cdot g(h)=1$.
\end{proposition}

\begin{proof}
Suppose $R=(g;f_1,\ldots,f_\ell)$ is an involution. Then, by $(\ref{eq:multipl})$

\begin{equation}
\label{eq:R^2}
R^2=\left(gg(h);\frac{f_1}{h}f_1(h),\ldots,\frac{f_\ell}{h}f_\ell(h)\right)=I.
\end{equation}

Thus, substituting $h=\sqrt[\ell]{f_1\cdots f_\ell}$ we have
\begin{equation}\label{eq:g_fi}
g(t)\cdot g\left(h(t)\right)=1\quad\textrm{and}\quad\frac{f_i(t)}{h(t)}f_i\left(h(t)\right)=t\quad\textrm{for all }i=1,2,\ldots,\ell.
\end{equation}

Consider the equations involving $f_i(t)$ for $i=1,2,\ldots,\ell$. Let's multiply these equations sides by sides. We get

\[
\frac{f_1f_2\cdots f_\ell}{h^{\ell}}f_1(h)\cdot f_2(h)\cdots f_\ell(h)=t^\ell
\quad\stackrel{f_1\cdots f_\ell=h^\ell}{\Longleftrightarrow}\quad
h^\ell(h)=t^\ell.
\]
Consequently, $h\left(h(t)\right)=(h\circ h)(t)=\omega\cdot t$ with some $\omega$ satisfying $\omega^\ell=1$. Composing the function $(h\circ h)(t)$ $\ell$ times, we obtain
\[
\underbrace{(h\circ h)\circ\cdots\circ (h\circ h)}_{\ell}(t)=\underbrace{h\circ h\circ\cdots\circ h}_{2\ell}(t)=t,
\]
that is the compositional order of $h$ is a divisor of~$2\ell$.
\end{proof}

Note that the necessary condition obtained in Proposition \ref{pro:3} is not sufficient.

\begin{example}
Consider the array $R=\left(-1;t-t^{3},\frac t{1-t^{2}}\right)$. One may observe that
$f_1(t)\cdot f_2(t)=t^2$, so $h(t)=\pm t$. Yet, $R^2=\left(1;t(1-t^{ 2})^2,\frac t{(1-t^{ 2})^2}\right)\neq I$.
\end{example}

\begin{remark}\label{rem:counterexample}
Denote the compositional order of $h$ by $d$. Although $d|2\ell$, the condition $d=2\ell$ does not imply $h(t)=\omega t$. The following example demonstrates this.

Note that when $\ell=1$, the multiple Riordan group degenerates to the classical Riordan group, and in this case $h=f_1$. Taking $f_1(t)=-\dfrac{t}{1+2t}$, we verify directly:
\[
f_1\bigl(f_1(t)\bigr)=\frac{-f_1(t)}{1+2f_1(t)}
=\frac{t/(1+2t)}{1/(1+2t)}=t.
\]
That is, $f_1$ is an involution of compositional order exactly $2$ ($d=2=2\ell$), yet
\[
f_1(t)=-t+2t^2-4t^3+\cdots
\]
is clearly not linear. Such non-linear involutions are already well known in the classical Riordan group theory (see the classification of Riordan involutions, e.g.\ the work of Cameron--Nkwanta \cite{CN}).

Thus $f_1$ has compositional order $d=2$, while its linear coefficient is $-1$. For $\ell =1$, $d=2\ell$, but $f_1(t)\not= -t$. Hence, $d=2\ell$ does not imply $h(t)=\omega t$.
\end{remark}

Let us now get back to examination of series $h$, $f_1$, $\ldots$, $f_\ell$ and $g$. In Proposition~\ref{pro:3} we have observed that the compositional order of $h$ is a divisor of $2\ell$. Formal power series of a finite order are described in \cite{Coh} (see also \cite{Bre,Rei}).

\begin{theorem}\label{thm:fin_ord}
\cite[Thm.2]{Coh}
If $n$ is a positive integer and $\omega$ is a primitive $n$'th root of unity in the field $F$ then for every infinite sequence $(a_k)_{1<k\neq nj+1}$ of elements of $F$ there exists a unique sequence $(a_{nj+1})_{j=1}^\infty$ such that the formal power series
\[
f(t)=\omega t+\sum_{k=2}^\infty a_kt^k
\]
has order $n$ in $\mathcal F_1$.
\end{theorem}

\begin{remark}
Theorem \ref{thm:fin_ord} can be interpreted as saying that formal power series, $f=\sum_{k\geq 0} f_k t^k$, of finite compositional order $n$ are parameterized by the coefficients with indices $k\not= 1\, (mod\, n)$, while the coefficients
$f_{nj+1}$ are uniquely forced by the condition $f^{\circ n}=t$, where $f^{\circ n}$ denotes the $n$-fold composition of $f$.
\end{remark}

Moreover, by \cite[Thm.1]{Coh} every $f(t)\in\bC[[t]]$ of order $n$ is conjugate to $\omega t$ ($\omega^n=1$) by
\[
f^*(t)=\frac 1n\sum_{j=1}^n\omega^{n-j}f^{(j)}(t).
\]

\begin{lemma}\label{lem:d_div_ell}
Let $R=(g;f_1,f_2,\ldots,f_\ell)$ be an involution in $\cM\cR$, and let $h=\sqrt[\ell]{f_1f_2\cdots f_\ell}$ have (finite) compositional order $d$ (cf.\ Proposition~\ref{pro:3}). If $d\mid \ell$, then $h(t)=\omega t$ for some $\omega$ with $\omega^\ell=1$, and consequently $R$ is diagonal, i.e.\ $R$ is of the form \eqref{Inv-2}.
\end{lemma}

\begin{proof}
By Theorem~\ref{thm:fin_ord}, since $h$ has order $d$,
\[
h(t)=\omega t+\sum_{k\ge 2}h_kt^k,\qquad \omega^d=1,
\]
and the coefficients $h_{dk+1}$ ($k\ge 1$) are the \emph{unique} ones compatible
with the remaining, freely chosen coefficients $h_j$ ($j\not\equiv 1\!\!\pmod d$).

By Corollary~\ref{cor:h_powers_l}, $h_j=0$ whenever $j\not\equiv 1\pmod \ell$.
Since $d\mid \ell$, every index of the form $j=\ell m+1$ ($m\ge 1$) satisfies
\[
j=\ell m+1=d\Big(\frac{\ell}{d}m\Big)+1\equiv 1\pmod d,
\]
so \emph{all} support-admissible indices already lie among the
"$d$-determined" indices $\{dk+1:k\ge1\}$. Equivalently, every
\emph{free} index $j\not\equiv1\pmod d$ satisfies $j\not\equiv1\pmod\ell$,
hence is forced to $h_j=0$ by the support condition alone.

Thus all free coefficients of $h$ vanish. But the trivial order-$d$ series
$\omega t$ also has all free coefficients equal to $0$ (and the same leading
coefficient $\omega$). By the uniqueness part of Theorem~\ref{thm:fin_ord},
the two series coincide: $h(t)=\omega t$.

Finally, since $d\mid\ell$, in particular $\omega^\ell=(\omega^d)^{\ell/d}=1$.
Repeating the computation already carried out in the proof of
Theorem~\ref{thm:diag_con_inv} (the case $\delta^\ell=1$ there) shows 
$g(t)^2=1$ and $f_i(t)f_i(\omega t)=\omega t^2$ force $g=\pm1$ and
$f_i(t)=\pm t$ for every $i$, i.e.\ $R$ is diagonal.
\end{proof}

\begin{theorem}\label{thm:descr_ser_new}
Suppose that a multiple Riordan array $R=(g;f_1,f_2,\ldots,f_\ell)$ is a
\emph{non-diagonal} involution, and let $h=\sqrt[\ell]{f_1\cdots f_\ell}$, of compositional order $d$. Then:
\begin{enumerate}
\item $d\mid 2\ell$ and $d\nmid \ell$; consequently $\omega:=h'(0)$ satisfies $\omega^{2\ell}=1$ but $\omega^{\ell}=-1$;
And
\item $g$ and $f_1,\ldots,f_\ell$ satisfy the relations

\begin{equation}\label{eq:general_case}
g(t)\,g\bigl(h(t)\bigr)=1,
\qquad
f_i(t)\,f_i\bigl(h(t)\bigr)=t\,h(t),\qquad i=1,\ldots,\ell.
\end{equation}
In general $h$ need not be linear. If, in the special case, $h(t)=\omega t$
holds identically, then \eqref{eq:general_case} simplifies to

\begin{equation}\label{eq:linear_case}
g(t)\,g(\omega t)=1,
\qquad
f_i(t)\,f_i(\omega t)=\omega\, t^2,\qquad i=1,\ldots,\ell,
\end{equation}
and, in the further special sub-case $\omega=-1$ (which forces $\ell$ to be odd),
\begin{equation}\label{eq:omega_minus1}
g(t)\,g(-t)=1,
\qquad
f_i(t)\,f_i(-t)=-t^2,\qquad i=1,\ldots,\ell.
\end{equation}
\end{enumerate}
\end{theorem}

\begin{proof}
By Proposition~\ref{pro:3}, $d\mid 2\ell$. If $d\mid\ell$, Lemma~\ref{lem:d_div_ell}
shows $R$ is diagonal, contradicting the hypothesis; hence $d\nmid\ell$. Since $d\mid 2\ell$, $\omega^{2\ell}=(\omega^d)^{2\ell/d}=1$, so $(\omega^\ell)^2=1$, i.e.\ $\omega^\ell=\pm1$. Since $h$ has exact order $d$, $\omega=h'(0)$ is a primitive $d$th root of unity (if $\omega^m=1$ with $m<d$, then $h^{\circ m}$ would be a series of finite order with linear coefficient $1$, hence $h^{\circ m}=t$). Therefore $\omega^\ell=1$ would give $d\mid\ell$, a contradiction. Hence $\omega^\ell=-1$, proving (1).

Part (2) is exactly the pair of identities established in \eqref{eq:g_fi} in the proof of Proposition \ref{pro:3}, i.e., $g(t)g(h(t))=1$ and $f_i(t)/h(t)\cdot f_i(h(t))=t$, which hold for \emph{any} involution, regardless of whether $h$ is linear, so no further argument is needed. Therefore, for the special case $h(t)=\omega t$, substituting directly into \eqref{eq:general_case} gives $g(t)g(\omega t)=1$ and $f_i(t)f_i(\omega t)=\omega t^2$, which is \eqref{eq:linear_case}.

Finally, suppose in addition $\omega=-1$. Write $f_i(t)=\sum_{k\ge0}f_{i,\ell k+1}t^{\ell k+1}$. Then

\[
f_i(-t)=\sum_{k\ge 0}f_{i,\ell k+1}(-1)^{\ell k+1}t^{\ell k+1}
=-\sum_{k\ge0}f_{i,\ell k+1}(-1)^{\ell k}t^{\ell k+1}.
\]
If $\ell$ is odd, $(-1)^{\ell k}=(-1)^k$, so comparing with $f_i(\omega t)=f_i(-t)$ (which holds since $\omega=-1$ is substituted directly into the argument) we get $f_i(t)f_i(-t)=\omega t^2=-t^2$, which is \eqref{eq:omega_minus1}.
If $\ell$ is even, $\omega=-1$ together with $\omega^\ell=-1$ is impossible; this confirms that $\omega=-1$ can only occur when $\ell$ is odd.
\end{proof}

\begin{remark}
By Cohen's theorem \cite[Thm.\ 1]{Coh}, since $h$ has finite order $d$, it is automatically conjugate (in $\F_1$) to the linear map $\omega t$, via $\varphi = \frac1d\sum_{j=1}^d \omega^{d-j} h^{(j)}$. This conjugacy is a general feature of \emph{any} finite-order series and carries no additional information about $R$ beyond the value of $d$ itself; in particular it does not imply $h(t)=\omega t$ outright. Consider the $\ell=1$, a counterexample is given in Remark \ref{rem:counterexample}, where $h=f_1$ has order $2$ but is not linear.
\end{remark}

\begin{example}
\label{ex:14}
We provide an example of an involution that follows from Theorem \ref{thm:descr_ser_new}.
We take $\ell=3$ and $d=2$. Indeed,
\[
d=2\mid 2\ell=6, \qquad d=2\nmid\ell=3.
\]
Since $d=2$, we take $\omega=-1$. 

We must choose the change of variables in a form compatible with the $3$-graded structure. Let
\[
\varphi(t)=t+at^4, \qquad a\in F.
\]
Thus $\varphi(t)\in tF[[t^3]]$. Define
\[
h(t)=\varphi^{-1}(-\varphi(t)).
\]
Then $h^{\circ2}(t)=t$ and $h'(0)=-1$. Moreover, $h(t)\in tF[[t^3]]$. Its expansion begins
\[
h(t)= -t-2at^4-8a^2t^7-56a^3t^{10}-\cdots.
\]
Hence, for $a\neq0$, $h$ is a nonlinear series of compositional order $d=2$.

From $h(t)=\varphi^{-1}(-\varphi(t))$, we have
\[
\varphi(h(t))=-\varphi(t).
\]
Define $v(t)=\varphi(t)^3$. Then
\[
v(h(t))=\varphi(h(t))^3 =-\varphi(t)^3=-v(t).
\]
Consequently, if
\[
u(t)=e^{v(t)}=e^{\varphi(t)^3},
\]
then
\[
u(t)u(h(t))=e^{v(t)}e^{v(h(t))}=1.
\]
Since
\[
\varphi(t)^3=t^3+3at^6+3a^2t^9+a^3t^{12},
\]
we have $u(t)\in F[[t^3]]$.

Now define
\[
f_1(t)=h(t)u(t),\qquad f_2(t)=h(t)u(t)^{-1},\qquad f_3(t)=h(t).
\]
Then
\[
f_i(t)\in tF[[t^3]], \qquad i=1,2,3,
\]
and
\[
f_1(t)f_2(t)f_3(t) = h(t)^3.
\]
Furthermore,

\begin{align*}
f_1(t)f_1(h(t)) &= h(t)u(t)\,h(h(t))u(h(t))\\
&= th(t)u(t)u(h(t))\\
&= th(t),
\end{align*}
and similarly,

\begin{align*}
f_2(t)f_2(h(t))&=h(t)u(t)^{-1}\,h(h(t))u(h(t))^{-1}\\
&=th(t),
\end{align*}
while
\[
f_3(t)f_3(h(t)) = h(t)h(h(t)) = th(t).
\]
Finally, with $g(t)=1$, we have
\[
g(t)g(h(t))=1.
\]
Therefore
\[
R=(1;f_1,f_2,f_3)
\]
satisfies
\[
g(t)g(h(t))=1, \qquad f_i(t)f_i(h(t))=th(t), \qquad i=1,2,3,
\]
and hence $R=\left(1;\varphi^{-1}(-\varphi(t))e^{\varphi(t)^3},\varphi^{-1}(-\varphi(t))e^{-\varphi(t)^3},\varphi^{-1}(-\varphi(t))\right)$ provides a nontrivial example of Theorem \ref{thm:descr_ser_new}. In particular for $a=1$ we obtain involution
\[
R=\begin{bmatrix}
1&&&&&&&&&&\\
0&-1&&&&&&&&&\\
0&0&1&&&&&&&&\\
0&0&0&-1&&&&&&&\\
0&-3&0&0&1&&&&&&\\
0&0&4&0&0&-1&&&&&\\
0&0&0&-6&0&0&1&&&&\\
0&-\frac{27}2&0&0&9&0&0&-1&&&\\
0&0&20&0&0&-10&0&0&1&&\\
0&0&0&-36&0&0&12&0&0&-1&\\
\vdots&&&&&&&&&&\ddots\\
\end{bmatrix}.
\]
\end{example}

Let us now provide more details for Case 2 of Theorem~\ref{thm:descr_ser_new}.

\begin{lemma}\label{lem:g(-t)}
Let $g(t)\in\mathcal F_0$. If
\[
g(t)g(-t)=1,
\]
then $g(t)=\pm e^{u(t)}$, where $u(t)$ is an odd formal power series.
\end{lemma}

\begin{proof}
Taking the formal logarithm of both sides gives
\[
\log g(t)+\log g(-t)=0.
\]
Let
\[
u(t)=\log\!\left(\frac{g(t)}{g_0}\right),
\]
where $g_0=g(0)$. Since $g(0)^2=1$, we have $g_0=\pm1$. Therefore,
\[
u(t)+u(-t)=0,
\]
which means that $u(t)$ is odd. Consequently,
\[
g(t)=g_0e^{u(t)}=\pm e^{u(t)}.
\]
\end{proof}

\begin{lemma}
\label{lem:f(-t)}
Let $\ell>1$ be odd and let $f(t)=\sum_{k=0}^\infty f_{k\ell}t^{k\ell+1}$. If a series $f(t)$ satisfies the equation

\begin{equation}
\label{eq:-t^2}
f(t)\cdot f(-t)=-t^2
\end{equation}
then it can be written in the form $f(t)=\pm te^{u(t)}$, where $u(t)$ is an odd function.
\end{lemma}

\begin{proof}
Let $f(t)=f_1t+\cdots$. Comparing the coefficient of $t^2$ in
\[
f(t)f(-t)=-t^2,
\]
gives $-f_1^2=-1$, and therefore $f_1=\pm1$.

Now define
\[
v(t)=\frac{f(t)}{f_1t}.
\]
Then $f(t)=f_1tv(t)$, and hence
\[
f(t)f(-t)=-f_1^2t^2v(t)v(-t).
\]
Since $f_1^2=1$, $v(t)v(-t)=1$. Applying Lemma~\ref{lem:g(-t)} yields $v(t)=e^{u(t)}$, where $u(t)$ is odd. Therefore
\[
f(t)=\pm te^{u(t)},
\]
which proves the lemma.
\end{proof}

Looking at the above results one may ask about necessary and
sufficient conditions on $u(t)$ under which $g(t)\in F[[t^\ell]]$, that is,
\[
g(t)=\sum_{k=0}^{\infty}g_{k\ell}t^{k\ell},
\]
and similarly, to characterize those odd formal power series $u_i(t)$ for which $f_i(t)=\pm te^{u_i(t)}$ belongs to $tF[[t^\ell]]$.

The condition that $u(t)$ is odd is not, by itself, sufficient to guarantee
that $e^{u(t)}\in F[[t^\ell]]$. For example, when $\ell=3$, the series $u(t)=t^3$ is odd, and
\[
e^{t^3} = 1+t^3+\frac{t^6}{2!}+\frac{t^9}{3!}+\cdots \in F[[t^3]].
\]
On the other hand, $u(t)=t+t^3$ is also odd, but
\[
e^{t+t^3}=1+t+\frac{t^2}{2!}+\cdots \notin F[[t^3]].
\]
Thus, in addition to being odd, $u(t)$ must satisfy a restriction on its exponents.

Throughout these considerations, we assume that $F$ is a field of characteristic zero, so that the formal exponential and logarithm are well defined.

Suppose that
\[
e^{u(t)}=\sum_{k=0}^{\infty}a_k t^k \in F[[t^\ell]].
\]
Since the constant term of $e^{u(t)}$ is $1$, we may write
\[
e^{u(t)}=1+v(t), \qquad v(t)\in t^\ell F[[t^\ell]].
\]
Taking the formal logarithm gives
\[
u(t) = \log(1+v(t)) = \sum_{k=1}^{\infty} \frac{(-1)^{k+1}}{k}v(t)^k.
\]
Since
\[
v(t)^k\in t^{k\ell}F[[t^\ell]] \subseteq t^\ell F[[t^\ell]]
\]
for every $k\geq1$, it follows that $u(t)\in t^\ell F[[t^\ell]]$. Thus the implication
\[
e^{u(t)}\in F[[t^\ell]] \quad\Longrightarrow\quad u(t)\in t^\ell F[[t^\ell]]
\]
does indeed follow directly from the formal logarithm.

Conversely, if $u(t)\in t^\ell F[[t^\ell]]$, then
\[
u(t)^k\in t^{k\ell}F[[t^\ell]] \subseteq F[[t^\ell]]
\]
for every $k\geq1$. Hence
\[
e^{u(t)} = \sum_{k=0}^{\infty}\frac{u(t)^k}{k!} \in F[[t^\ell]].
\]
Consequently, we have the equivalence
\[
e^{u(t)}\in F[[t^\ell]] \quad\Longleftrightarrow\quad u(t)\in t^\ell F[[t^\ell]].
\]

We next impose the additional requirement that $u(t)$ be odd. Write
\[
u(t)=\sum_{k=1}^{\infty}c_k t^{k\ell}.
\]
If $\ell$ is even, then every exponent $k\ell$ is even. Therefore every series in $t^\ell F[[t^\ell]]$ contains only even powers of $t$. If such a series is also odd, it must be identically zero. Thus if $\ell\ \text{even}$, then
\[
\left\{ u(t)\in t^\ell F[[t^\ell]]: u(-t)=-u(t) \right\} =\{0\}.
\]

Now suppose that $\ell$ is odd. In this case, $k\ell$ has the same parity as $k$. Therefore $u(-t)=-u(t)$ if and only if
$c_k=0$ for every even $k$. Consequently,
\[
u(t) = \sum_{j=0}^{\infty} c_{2j+1}t^{(2j+1)\ell}.
\]
Equivalently,
\[
u(t)\in t^\ell F[[t^\ell]] \ \text{and}\  u(-t)=-u(t)
\]
if and only if
\[
u(t)\in t^\ell F[[t^{2\ell}]]
\]
for odd $\ell$.

Thus the complete characterization is that if $\ell$ is even, then $u(t)=0$; if $\ell$ is odd, then

\[
u(t)= \sum_{j=0}^{\infty} c_{2j+1}t^{(2j+1)\ell}.
\]
In particular, when $\ell=3$,
\[
u(t)=c_1t^3+c_3t^9+c_5t^{15}+\cdots.
\]
For example,
\[
\sin(t^3) = t^3-\frac{t^9}{3!} +\frac{t^{15}}{5!}-\cdots
\]
has exactly this form. Similarly,
\[
\sin(3t^3) = 3t^3-\frac{27t^9}{3!} +\frac{243t^{15}}{5!}-\cdots
\]
also has the required form.

Therefore, for odd $\ell$, all series $g(t)$ satisfying
\[
g(t)=\pm e^{u(t)}, \qquad g(t)\in F[[t^\ell]], \qquad u(-t)=-u(t),
\]
are precisely of the form
\[
g(t) = \pm \exp\left( \sum_{j=0}^{\infty} c_{2j+1}t^{(2j+1)\ell}\right).
\]

Likewise, if $f_i(t)=\delta_i t e^{u_i(t)}$, then, for odd $\ell$, the corresponding series $u_i(t)$ have the form
\[
u_i(t) = \sum_{j=0}^{\infty} c_{i,2j+1}t^{(2j+1)\ell}.
\]
Consequently,
\[
f_i(t) = \delta_i t \exp\left( \sum_{j=0}^{\infty} c_{i,2j+1}t^{(2j+1)\ell} \right).
\]

This gives a complete and explicit description of the odd formal power
series $u(t)$ for which $e^{u(t)}\in F[[t^\ell]]$. In particular, when $\ell$ is odd,
it is equivalent to requiring that only the powers
\[
t^\ell,\quad t^{3\ell},\quad t^{5\ell},\quad\ldots
\]
occur in $u(t)$.

Before presenting examples let us note that although some case of Theorem~\ref{thm:descr_ser_new} establishes existence of involutions in $\cM\cR$, one should be notice that taking $h(t)=\omega t$, from the equality
\[
f_1(t)\cdots f_\ell(t)=\left(h(t)\right)^\ell=\omega^\ell t^\ell=\pm t^\ell,
\]
we deduce that every $p\ell$-th column will be of the form $\pm g(t)$, and also the other columns will behave periodically up to a shift.

\begin{example}\label{exa_2.13}
From Eq.~$(\ref{eq:R^2})$ and a particular case of Theorem~\ref{thm:descr_ser_new} and Corollary~\ref{cor:h_powers_l} we conclude that for the case $\ell=3$ and $h(t)=-t$ the involutions are of the form
\[
\pm\left(e^{u(t)};\delta_1te^{u_1(t)},\delta_2te^{u_2(t)},-\delta_1\delta_2te^{-u_1(t)-u_2(t)}\right),
\]
where $u(t)=\sum_{k=0}^\infty u_{3k}t^{3k}$, $u_1(t)=\sum_{k=0}^\infty u_{1,3k}t^{3k}$, $u_2(t)=\sum_{k=0}^\infty u_{2,3k}t^{3k}$, are odd. 
For instance
\[
\begin{array}{rl}
R&=\left(e^{-t^3};te^{\sin t^3},te^{\sin 3t^3},-te^{-2\sin 2t^3\cos t^3}\right)\\
&=\begin{bmatrix}
1		  & &&		 &  &  &  & & & \\
0		  &1&&		 &  &  &  & & & \\
0		  &0&1		 &  &  &  & & & \\
-1		  &0&0		 &-1&  &  & & & \\
0		  &0&0		 &0 &-1&  & & & \\
0		  &0&3		 &0 &0 &-1& & & \\
\frac 12&0&0		 &1 &0 &0 &1& & \\
0		  &0&0		 &0 &0 &0 &0&1& \\
\vdots&&&&&&&&\ddots\\
\end{bmatrix},\\
\end{array}
\]
\[
\begin{array}{rl}
\hat R& =\left(1;-te^{t^3},te^{2t^3},te^{-3t^3}\right)\\
& =\begin{bmatrix}
1&         &  &  &        & & &  &\\
0&-1       &  &  &        & & &  &\\
0&0        &-1&  &        & & &  &\\
0&0        &0 &-1&        & & &  &\\
0&-1&0 &0 &1       & & &  &\\
0&0        &-3&0 &0       &1& &  &\\
0&0        &0 &0 &0       &0&1&  &\\
0&-\frac 12&0 &0 &1&0&0&-1&\\
\vdots&&&&&&&&\ddots\\
\end{bmatrix}.
\end{array}
\]
are such involutions. 
\end{example}

Let us now discuss functional equations of Theorem~\ref{thm:descr_ser_new} in more detail.
Recall that in that case the series $g,f_1,f_2,\ldots,f_\ell$ satisfy the equations
\[
g(t)\,g\bigl(h(t)\bigr)=1 \qquad\text{and}\qquad
f_i(t)\,f_i\bigl(h(t)\bigr)=t\,h(t),
\]
where $h$ has finite compositional order $d$, with $d\mid 2\ell$ and
$d\nmid\ell$ (equivalently, $h$ is conjugate in $\F_1$ to $\omega t$ for
some $\omega$ with $\omega^d=1$; this conjugacy, guaranteed by
Cohen's theorem \cite[Thm.~1]{Coh}, holds automatically for any series of finite
order and carries no further information beyond the value of $d$).

First observe that $f_i(t)f_i(h(t))=t\,h(t)$ can be rewritten as
\[
\frac{f_i(t)}{t}\cdot\frac{f_i(h(t))}{h(t)}=1.
\]
Substituting $F_i(t)=f_i(t)/t$, we obtain $F_i(t)\,F_i(h(t))=1$, i.e.\ $F_i$
satisfies the \emph{same} functional equation as $g$. Hence it suffices to describe the solutions of
\begin{equation}\label{eq:gg(h)}
g(t)\,g\bigl(h(t)\bigr)=1.
\end{equation}

\begin{theorem}\label{thm:case_2-new-2}
Let $\ell>1$, and suppose $g(t)=\sum_{k=0}^\infty g_kt^{k\ell}\in\F_0$
satisfies \eqref{eq:gg(h)}, where $h\in\F_1$ has compositional order $d$
with $d\mid 2\ell$ and $d\nmid\ell$ (so, in particular, $d$ is necessarily
even). Write $d=2k$. Then
$g(t)=\alpha(t)\,\alpha\bigl(h^{\circ 2}(t)\bigr)
\cdots \alpha\bigl(h^{\circ 2(k-1)}(t)\bigr)$ for some $\alpha\in\F_0$ such
that $R_\alpha=(\alpha,h)$ has compositional order dividing $2k$ in the
Riordan group $\cR$.
\end{theorem}

\begin{proof}
Since $d\mid 2\ell$ and $d\nmid\ell$, we first check that $d$ must be even.
If $d$ were odd, then $\gcd(d,2)=1$ and $d\mid 2\ell$ would force $d\mid
\ell$ (Euclid's lemma), contradicting $d\nmid\ell$. Hence $d$ is even; write
$d=2k$.

We first degenerate odd-order case, excluded by hypothesis. For
completeness we record what happens if one drops the requirement
$d\nmid\ell$ and allows $d=2k+1$ odd. From $h^{\circ(2k+1)}(t)=t$ we get
$\bigl(h^{\circ 2k}(t)\bigr)\circ h(t)=t$, i.e.\
$\bigl[(h\circ h)^{\circ k}\bigr]\circ h(t)=t$. Writing $h\circ h=\omega t$
(cf.\ Proposition~\ref{pro:3}), this gives $(\omega^k t)\circ h(t)=t$, hence
\[
h(t)=\frac{t}{\omega^{k}}.
\]
Since $d=2k+1$ is odd and $d\mid 2\ell$, Euclid's lemma forces $d\mid\ell$;
writing $\ell=dj$ we get $\omega^{\ell}=(\omega^{d})^{j}=1$ \emph{exactly}
(not merely $\omega^\ell=\pm1$). Consequently
$\left(1/\omega^{k}\right)^{\ell}=(\omega^{\ell})^{-k}=1$ always, so
\eqref{eq:gg(h)} reduces to $g(t)^2=1$, whose only solutions are
$g(t)=\pm1$. By Lemma~\ref{lem:d_div_ell} this exactly corresponds to $R$
being diagonal. Thus, the odd-order case never yields a non-diagonal
involution, and under the standing hypothesis $d\nmid\ell$ of the theorem,
$d$ is automatically even, as claimed.

Now, we discuss the even-order case $d=2k$. Consider the functional equation
\begin{equation}
\label{eq:equiv_dd(h)-new}
\alpha(t)\,\alpha\bigl(h(t)\bigr)\cdots\alpha\bigl(h^{\circ(2k-1)}(t)\bigr)=1,
\qquad \alpha\in\F_0.
\end{equation}
Its solutions $\alpha$ are exactly those for which $R_\alpha=(\alpha,h)$
has compositional order dividing $2k$ in $\cR$: indeed, $R_\alpha^{\,2k}=
\bigl(\alpha\,\alpha(h)\cdots\alpha(h^{\circ(2k-1)}),\,h^{\circ 2k}\bigr)=
\bigl(\alpha\,\alpha(h)\cdots\alpha(h^{\circ(2k-1)}),\,t\bigr)$, which
equals the identity precisely when \eqref{eq:equiv_dd(h)-new} holds. For any
such $\alpha$, set
\[
g(t):=\alpha(t)\,\alpha\bigl(h^{\circ2}(t)\bigr)\cdots
\alpha\bigl(h^{\circ2(k-1)}(t)\bigr).
\]
Then
\[
\Bigl[\alpha\,\alpha(h^{\circ2})\cdots\alpha(h^{\circ2(k-1)})\Bigr]\cdot
\Bigl[\alpha(h)\,\alpha(h^{\circ3})\cdots\alpha(h^{\circ(2k-1)})\Bigr]=1
\]
by \eqref{eq:equiv_dd(h)-new}, and the second bracket is exactly $g(h(t))$.
Hence $g(t)\,g(h(t))=1$, i.e.\ $g$ solves \eqref{eq:gg(h)}.

 Conversely, let $g$ solve \eqref{eq:gg(h)}. Replacing $t$ by $h(t)$ in $g(t)g(h(t))=1$ gives $g(h(t))\,g(h^{\circ2}(t))=1$, hence
\[
g\bigl(h^{\circ 2}(t)\bigr)=\frac{1}{g(h(t))}=g(t),
\qquad\text{and therefore}\qquad g\bigl(h^{\circ 2j}(t)\bigr)=g(t)\quad (j\ge 0).
\]
Let $\alpha\in\F_0$ be a formal $k$th root of $g$, i.e.\ $\alpha^k=g$ (it exists over $\bC$ because $g(0)\neq0$). Then $\alpha(h^{\circ 2j})=\alpha$ for all $j$ (both sides are $k$th roots of $g(h^{\circ 2j})=g$ with the same constant term), so
\[
\alpha(t)\,\alpha\bigl(h^{\circ2}(t)\bigr)\cdots\alpha\bigl(h^{\circ2(k-1)}(t)\bigr)=\alpha(t)^k=g(t),
\]
and
\[
\prod_{j=0}^{2k-1}\alpha\bigl(h^{\circ j}(t)\bigr)=\alpha(t)^k\,\alpha\bigl(h(t)\bigr)^k=g(t)\,g\bigl(h(t)\bigr)=1,
\]
which is \eqref{eq:equiv_dd(h)-new}. Thus $(\alpha,h)$ has order dividing $2k$ in $\cR$, and $g$ is obtained from $\alpha$ as stated. (This also shows that the factorization of $g$ in the theorem is essentially $g=\alpha^k$.)

Finally, we note that every solution $g$ of \eqref{eq:gg(h)} gives a Riordan element $(g,h)$ of exact order $2k$.
Indeed, by the Riordan group law,
\[
(g,h)^2=\bigl(g(t)g(h(t)),h^{\circ2}(t)\bigr)=\bigl(1,h^{\circ2}(t)\bigr).
\]
Consequently,
\[
(g,h)^{2k}=\bigl(1,h^{\circ2k}(t)\bigr)=(1,t).
\]
On the other hand, the projection $\pi:\mathcal R\longrightarrow\mathcal F_1$, $\pi(g,h)=h$,
is a group homomorphism. Hence the compositional order of $h$ divides the order of $(g,h)$. Since $h$ has compositional order $2k$, we obtain
\[
2k\mid\operatorname{ord}_{\mathcal R}(g,h)
\qquad\text{and}\qquad \operatorname{ord}_{\mathcal R}(g,h)\mid2k.
\]
Therefore $\operatorname{ord}_{\mathcal R}(g,h)=2k$.

The factorization
\[
g(t)=\alpha(t)\alpha\bigl(h^{\circ2}(t)\bigr)\cdots \alpha\bigl(h^{\circ2(k-1)}(t)\bigr)
\]
may be viewed as the even-orbit half-product associated with the finite-order Riordan element $(\alpha,h)$. Indeed, if
$(\alpha,h)$ has order $2k$, then
\[
\prod_{j=0}^{2k-1}\alpha\bigl(h^{\circ j}(t)\bigr)=1,
\]
and hence
\[
g(t)g(h(t))= \prod_{j=0}^{2k-1}\alpha\bigl(h^{\circ j}(t)\bigr)=1.
\]
This construction is closely related to the general characterization of finite-order Riordan elements in \cite[Thm.~1]{Coh_2}, where the multiplicative component of a finite-order Riordan element is characterized in terms of a suitable coboundary (equivalently, an eigenvector). We do not need that characterization here, however, since the above direct computation suffices for the present theorem.
\end{proof}

\begin{remark}
Theorem~\ref{thm:case_2-new-2} shows that, once the excluded (odd-order,
diagonal-forcing) case is removed, the classification in part (2) of
Theorem~\ref{thm:descr_ser_new} is governed entirely by even divisors $d=2k$ of
$2\ell$ with $d\nmid\ell$; the construction $g=\alpha\,\alpha(h^{\circ 2})
\cdots\alpha(h^{\circ2(k-1)})$ describes all such $g$ (and, via
$F_i(t)=f_i(t)/t$, all such $f_i$) in terms of Riordan elements $(\alpha,h)$ of order dividing $2k$ (they are not involutions in general).
\end{remark}

Before illustrating Theorem \ref{thm:case_2-new-2} let us a propose one more approach to multiple Riordan involutions. Observe that since $g(t)=\sum_{k=0}^\infty g_{\ell k}t^{\ell k}$ and $f_i(t)=\sum_{k=0}^\infty f_{i,\ell k+1}t^{\ell k+1}$, the columns of $R=\left(g;f_1,f_2,\ldots,f_\ell\right)$ that are labeled by numbers whose residue modulo $\ell$ is $i$ ($i=0,1,\ldots,\ell-1$) may have nonzero entries only in the rows
labeled by numbers whose residue modulo $\ell$ is also $i$. As the product $AB$ of
two matrices consists of dot products of the $n$-th row of $A$ by the $m$-th column
of $B$ in the position $(n,m)$, it follows that in the case of $\ell$-tuple Riordan arrays
the result of multiplication consists of $\ell$ products of pairs of arrays. To formalize it,
let us introduce the following definition, based on \cite{thi}.

\begin{definition}
Let $M_i$ for $i=0,1,\ldots,\ell-1$ be $\mathbb N_0\times\mathbb N_0$ lower triangular arrays. We call the $\mathbb N_0\times\mathbb N_0$ lower triangular array $R$ a generalized direct sum of $M_0,\ldots,M_{\ell-1}$
and write
\[
R=\oplus_{i=0}^{\ell-1} M_i,
\]
if
\[
R_{nm}=\begin{cases}
(M_i)_{uv}\quad\textrm{if } n=i+u\ell,\; m=i+v\ell,\\
0\quad\textrm{otherwise.}
\end{cases}
\]
\end{definition}

Thus, the $\ell$-tuple Riordan array can be treated as the generalized direct sum of exactly
$\ell$ (compression) Riordan arrays, where one for each residue class mod $\ell$:
\[
\left(A_1(z),q(z)\right),\; \left(A_2(z),q(z)\right),\;\ldots,\;
\left(A_\ell(z),q(z)\right),
\]
where
\begin{equation}
\label{eq:hats_defin}
\begin{array}{l}
g(t)=G(z),\quad f_i(t)=tF_i(z),\quad q(z)=z\prod_{i=1}^\ell F_i(z),\\
\quad A_j(z)=G(z)\prod_{i=1}^{j-1}F_i(z)\quad\textrm{with } z=t^\ell.\\
\end{array}
\end{equation}

Indeed, column $k=j\ell+(i-1)$, $1\le i\le\ell$, of $R$ has generating function $g f_1\cdots f_{i-1}(f_1\cdots f_\ell)^j=t^{i-1}A_i(z)\,q(z)^j$, so the entries in rows $n=(i-1)+u\ell$ and columns $k=(i-1)+j\ell$ form the Riordan array $(A_i(z),q(z))$. No further array $(A_{\ell+1},q)$ is needed: since $\prod_{i=1}^\ell F_i(z)=q(z)/z$ by \eqref{eq:hats_defin}, $A_{\ell+1}=A_1\,q/z$ would only describe the \emph{next} column of $(A_1,q)$ and carries no independent information.

It can be checked that for the generalized direct sums we have the rule
\[
\left(\oplus_{i=0}^{\ell-1} M_i\right)\cdot\left(\oplus_{i=0}^{\ell-1} N_i\right)=\oplus_{i=0}^{\ell-1} \left(M_i\cdot N_i\right).
\]
Therefore, as proved in \cite{Pet} (see also \cite{Sl}) the group $\cM\cR$ can be embedded into the direct product of $\ell$ copies of $\cR$. This fact yields

\begin{corollary}
\label{cor:hat_inv}
The $\ell$-tuple Riordan array is an involution if and only if all the Riordan arrays
\[
\left(A_1(z),q(z)\right),\; \left(A_2(z),q(z)\right),\;\ldots,\;
\left(A_\ell(z),q(z)\right),
\]
with $A_1,\ldots,A_\ell$ and $q$ defined as in $(\ref{eq:hats_defin})$, are involutions.
\end{corollary}

As it is known that a Riordan array $\left(g,f\right)$ is an involution if and only if
\[
g\cdot g(f)=1\quad\textrm{and}\quad f(f)=t,
\]
we immediately obtain

\begin{corollary}
\label{cor:another_descr}
A multiple Riordan array $\left(g;f_1,\ldots,f_\ell\right)$ is an involution if and only if the series $A_i$ and $q$, defined as in $(\ref{eq:hats_defin})$, satisfy
\begin{equation}
\label{eq:anoth_descr}
q(q(t))=t\qquad\textrm{and}\qquad
A_i(t)\cdot A_i(q(t))=1 \textrm{ for } i=1,\ldots,\ell.
\end{equation}
\end{corollary}

Let us note that the above results imply the following explicit construction.

\begin{corollary}
\label{cor:construction}
Given $\ell$ Riordan involutions $R_i=\left(A_i(z),q(z)\right)$, {\color{blue} $i=1,2,\ldots,\ell$}
(sharing the same second component $q$, with $q(q(z))=z$ and $A_i(z)A_i(q(z))=1$ for each $i$), the $\ell$-tuple Riordan array
\begin{equation}
\label{eq:construction}
R=\left(A_1(t^\ell);\;
t\frac{A_2(t^\ell)}{A_1(t^\ell)},\;
t\frac{A_3(t^\ell)}{A_2(t^\ell)},\;\ldots,\;
t\frac{A_\ell(t^\ell)}{A_{\ell-1}(t^\ell)},\;
\frac{q(t^\ell)A_1(t^\ell)}{t^{\ell-1}A_\ell(t^\ell)}
\right)
\end{equation}
is an $\ell$-tuple Riordan involution.
\end{corollary}

\begin{proof}
Write $R=(g;f_1,\ldots,f_\ell)$ for the array \eqref{eq:construction} and, with $z=t^\ell$, put
\[
G(z)=A_1(z),\qquad F_i(z)=\frac{A_{i+1}(z)}{A_i(z)}\ (i=1,\ldots,\ell-1),\qquad F_\ell(z)=\frac{q(z)\,A_1(z)}{z\,A_\ell(z)},
\]
so that $g(t)=G(t^\ell)$ and $f_i(t)=tF_i(t^\ell)$ for $i=1,\ldots,\ell$. Since $A_i\in\F_0$ and $q\in\F_1$, we have $G,F_i\in\F_0$, i.e.\ $g\in\F_0\cap\bC[[t^\ell]]$ and $f_i\in\F_1\cap t\bC[[t^\ell]]$, so $R\in\cM\cR$. We now compute the series attached to $R$ by \eqref{eq:hats_defin}. By telescoping,
\[
G(z)\prod_{i=1}^{j-1}F_i(z)=A_1(z)\prod_{i=1}^{j-1}\frac{A_{i+1}(z)}{A_i(z)}=A_j(z),\qquad j=1,\ldots,\ell,
\]
so the series $A_j$ of \eqref{eq:hats_defin} attached to $R$ are exactly the given $A_j$. Moreover,
\[
z\prod_{i=1}^{\ell}F_i(z)=z\cdot\frac{A_\ell(z)}{A_1(z)}\cdot\frac{q(z)\,A_1(z)}{z\,A_\ell(z)}=q(z),
\]
so the series $q$ attached to $R$ is the given $q$. By hypothesis $q(q(z))=z$ and $A_j(z)A_j(q(z))=1$ for $j=1,\ldots,\ell$, which are the conditions \eqref{eq:anoth_descr}. Hence $R$ is an involution by Corollary~\ref{cor:another_descr}.

Conversely, the same computation shows that every $\ell$-tuple involution is of the form \eqref{eq:construction}: if $R=(g;f_1,\ldots,f_\ell)$ is an involution and $A_j,q$ are its series \eqref{eq:hats_defin}, then $F_i=A_{i+1}/A_i$ for $i<\ell$ and $F_\ell=q/(z\prod_{i<\ell}F_i)=qA_1/(zA_\ell)$. Thus \eqref{eq:construction} parametrizes \emph{all} $\ell$-tuple Riordan involutions by $\ell$-tuples of Riordan involutions with a common second component.
\end{proof}

\begin{example}
\label{ex:diag_family}
Observe that for any $\alpha_i$, the arrays
\[
R_0=(e^{\alpha_0t},-t),\; R_1=(e^{\alpha_1t},-t),\;\ldots,\;
R_{\ell-1}=(e^{\alpha_{\ell-1}t},-t)
\]
are Riordan involutions (indeed $e^{\alpha_i t}\cdot e^{\alpha_i(-t)}=1$ and $(-t)\circ(-t)=t$), sharing the common second component $q(t)=-t$. By Corollary~\ref{cor:construction}, the resulting $\ell$-tuple Riordan array
\[
R=\left(e^{\alpha_0t^\ell};\;
te^{(\alpha_1-\alpha_0)t^{\ell}},\;
te^{(\alpha_2-\alpha_1)t^\ell},\;\ldots,\;
te^{(\alpha_{\ell-1}-\alpha_{\ell-2})t^\ell},\;
-t\,e^{(\alpha_0-\alpha_{\ell-1})t^\ell}\right)
\]
is an $\ell$-tuple Riordan involution, for arbitrary $\alpha_0,\ldots,\alpha_{\ell-1}$. (In the notation of Corollary~\ref{cor:construction}: $A_j(z)=e^{\alpha_{j-1}z}$, $j=1,\ldots,\ell$, and $q(z)=-z$, so that the last component is $q(t^\ell)A_1(t^\ell)/(t^{\ell-1}A_\ell(t^\ell))=-t\,e^{(\alpha_0-\alpha_{\ell-1})t^\ell}$, for every $\ell$.)
\end{example}

Let us now show an example of an array built according to Theorem~\ref{thm:case_2-new-2}.

\begin{example}
\label{ex:ell6-final}
We illustrate Theorem~\ref{thm:case_2-new-2} for $\ell=6$ and $d=4$ ($k=2$), so that the resulting involutions have the form
\begin{equation}\label{eq:ell6_form}
R=\bigl(\beta_0(t);\,t\beta_1(t),\ldots,t\beta_6(t)\bigr),
\qquad \beta_j(t)=\alpha_j(t)\,\alpha_j\bigl(h^{\circ2}(t)\bigr),
\end{equation}
where each pair $(\alpha_j,h)$ has order $4$ in $\cR$, and $\beta_j\in\bC[[t^6]]$, $h\in t\bC[[t^6]]$.

First, we give a graded change of basis. To keep the required support we conjugate by the Riordan array
\[
X=(\sigma,\chi),\qquad \sigma(t)=\frac{1}{1-rt^6},\quad \chi(t)=\frac{t}{1-t^6},\qquad r\in\bC,
\]
for which $\sigma\in\bC[[t^6]]$ and $\chi\in t\bC[[t^6]]$. By Lagrange inversion, $\bar\chi\in t\bC[[t^6]]$ is
\[
\bar\chi(t)=\sum_{k\ge0}\frac{(-1)^k}{6k+1}\binom{6k+1}{k}t^{6k+1}=t-t^7+6t^{13}-51t^{19}+506t^{25}-\cdots .
\]
Since $\bar\chi=t\,(1-\bar\chi^{6})$, the series
\begin{align*}
u(t):=\bar\chi(t)^6=1-\frac{\bar\chi(t)}{t}
&=\sum_{m\ge1}\frac{(-1)^{m-1}}{m}\binom{6m}{m-1}t^{6m}\\
&=t^6-6t^{12}+51t^{18}-506t^{24}+5481t^{30}-\cdots
\end{align*}
belongs to $t^6\bC[[t^6]]$ and is the unique solution of $u=t^6(1-u)^6$ with $u(0)=0$.

Then, we derive the order-$4$ elements $(\alpha_r,h)$. Conjugating $(1,it)$, which has order $4$, we get
\[
(\alpha_r,h):=X^{-1}(1,it)X=\left(\frac{1}{\sigma(\bar\chi)},\bar\chi\right)(1,it)(\sigma,\chi)
=\left(\frac{\sigma(i\bar\chi)}{\sigma(\bar\chi)},\ \chi(i\bar\chi)\right).
\]
Because $(i\bar\chi)^6=-\bar\chi^6=-u$, both components are rational in $u$:
\[
\alpha_r(t)=\frac{1-r\,u(t)}{1+r\,u(t)},\qquad
h(t)=\frac{i\bar\chi(t)}{1+u(t)}=i\,t\,\frac{1-u(t)}{1+u(t)}=i\,t\,\alpha_1(t).
\]
Thus $h=i\left(t-2t^7+14t^{13}-128t^{19}+1326t^{25}-\cdots\right)$ is the same for all $r$, $\alpha_r\in\bC[[t^6]]$ and $h\in t\bC[[t^6]]$. The key identity is
\[
\bar\chi\bigl(h(t)\bigr)=\bar\chi\bigl(\chi(i\bar\chi(t))\bigr)=i\bar\chi(t),
\qquad\text{hence}\qquad u\bigl(h(t)\bigr)=-u(t).
\]
It gives at once $\alpha_r(h)=\frac{1+ru}{1-ru}=\frac1{\alpha_r}$, i.e.\ $\alpha_r\,\alpha_r(h)=1$, and
\[
h\bigl(h(t)\bigr)=i\,h(t)\,\alpha_1\bigl(h(t)\bigr)=i\cdot it\,\alpha_1(t)\cdot\alpha_1(t)^{-1}=-t .
\]
So $h$ has compositional order $d=4$, $\omega=h'(0)=i$ satisfies $\omega^6=-1$ as required by Theorem~\ref{thm:descr_ser_new}(1), and $(\alpha_r,h)^2=(\alpha_r\alpha_r(h),h^{\circ2})=(1,-t)$, so $(\alpha_r,h)$ has order $4$ in $\cR$.

Thirdly, we construct the series $\beta_j$. Since $h^{\circ2}(t)=-t$ and $\alpha_r\in\bC[[t^6]]$, we have $\alpha_r(h^{\circ2}(t))=\alpha_r(-t)=\alpha_r(t)$, so the series in \eqref{eq:ell6_form} are
\[
\beta_r(t):=\alpha_r(t)\,\alpha_r\bigl(h^{\circ2}(t)\bigr)=\left(\frac{1-r\,u(t)}{1+r\,u(t)}\right)^{2},
\qquad \beta_r(t)\,\beta_r\bigl(h(t)\bigr)=1 .
\]

Fourthly, we give the product condition. The components of \eqref{eq:ell6_form} must satisfy $\prod_{j=1}^6 t\beta_j=h^6=-t^6\alpha_1^6$, i.e.\ $\beta_1\cdots\beta_6=-\alpha_1^6$. Hence $\beta_0=\beta_{r_0}$ and $\beta_j=\beta_{r_j}$ ($j=1,\ldots,5$) can be chosen freely, and the last one is forced:
\[
\beta_6=-\frac{\alpha_1^6}{\beta_{r_1}\cdots\beta_{r_5}}=\alpha_6(t)\,\alpha_6\bigl(h^{\circ2}(t)\bigr),
\qquad \alpha_6:=\frac{i\,\alpha_1^3}{\alpha_{r_1}\cdots\alpha_{r_5}} .
\]
Here $\alpha_6\alpha_6(h)=i^2=-1$, so $(\alpha_6,h)^2=(-1,-t)$ and $(\alpha_6,h)$ again has order $4$, in accordance with \eqref{eq:ell6_form}. We obtain the family of $6$-tuple Riordan involutions
\begin{equation}\label{eq:ell6_family}
R=\left(\beta_{r_0};\ t\beta_{r_1},\ t\beta_{r_2},\ t\beta_{r_3},\ t\beta_{r_4},\ t\beta_{r_5},\ -\frac{t\,\alpha_1^6}{\beta_{r_1}\cdots\beta_{r_5}}\right),
\qquad r_0,\ldots,r_5\in\bC .
\end{equation}
Indeed, $g\,g(h)=\beta_{r_0}\beta_{r_0}(h)=1$, $f_jf_j(h)=t\,h\,\beta_{r_j}\beta_{r_j}(h)=t\,h$ for $j\le5$, and $f_6f_6(h)=t\,h\,\beta_6\beta_6(h)=t\,h$, so \eqref{eq:general_case} holds. $R$ is non-diagonal because $h$ is not linear.

Fifthly, we give an explicit instance. Take $r_0=2$ and $(r_1,\ldots,r_5)=(1,1,1,2,-2)$. Since $\beta_2\beta_{-2}=1$, \eqref{eq:ell6_family} becomes
\[
R=\left(\beta_2;\ t\beta_1,\ t\beta_1,\ t\beta_1,\ t\beta_2,\ \frac{t}{\beta_2},\ -t\right),
\]
where
\begin{align*}
\beta_1(t)&=\left(\frac{1-u}{1+u}\right)^2=1-4t^6+32t^{12}-312t^{18}+3360t^{24}-\cdots,\\
\beta_2(t)&=\left(\frac{1-2u}{1+2u}\right)^2=1-8t^6+80t^{12}-888t^{18}+10448t^{24}-\cdots,\\
\frac1{\beta_2(t)}&=1+8t^6-16t^{12}+120t^{18}-1104t^{24}+\cdots .
\end{align*}
All coefficients are integers, and
\[
R=\left[\begin{array}{cccccccccccccccc}
1&&&&&&&&&&&&&&&\\
0&1&&&&&&&&&&&&&&\\
0&0&1&&&&&&&&&&&&&\\
0&0&0&1&&&&&&&&&&&&\\
0&0&0&0&1&&&&&&&&&&&\\
0&0&0&0&0&1&&&&&&&&&&\\
-8&0&0&0&0&0&-1&&&&&&&&&\\
0&-12&0&0&0&0&0&-1&&&&&&&&\\
0&0&-16&0&0&0&0&0&-1&&&&&&&\\
0&0&0&-20&0&0&0&0&0&-1&&&&&&\\
0&0&0&0&-28&0&0&0&0&0&-1&&&&&\\
0&0&0&0&0&-20&0&0&0&0&0&-1&&&&\\
80&0&0&0&0&0&20&0&0&0&0&0&1&&&\\
0&144&0&0&0&0&0&24&0&0&0&0&0&1&&\\
0&0&224&0&0&0&0&0&28&0&0&0&0&0&1&\\
0&0&0&320&0&0&0&0&0&32&0&0&0&0&0&1\\
\vdots&&&&&&&&&&&&&&&\ddots
\end{array}\right].
\]
Here, we also checked by exact computation: $\chi(\bar\chi(t))=t$, $u=t^6(1-u)^6$, $u(h)=-u$, $h(h(t))=-t$, $f_1\cdots f_6=h^6$, and the $40\times40$ leading block of $R^2$ is the identity.

Finally, we give the compressed form of the example. By Corollary~\ref{cor:construction}, every $6$-tuple Riordan involution corresponds to six Riordan involutions $(A_j(z),q(z))$, $j=1,\ldots,6$, in the variable $z=t^6$ that share the same second component $q$. Let us identify these for the family \eqref{eq:ell6_family}. Write $u(t)=U(z)$. Then $U=z(1-U)^6$, i.e.\ $z=\varphi(U)$ with
\[
\varphi(z)=\frac{z}{(1-z)^6},\qquad U=\varphi^{-1}(z).
\]
By \eqref{eq:hats_defin} and the formula $h=it\,\alpha_1$ obtained above,
\[
q(z)=h(t)^6=-t^6\alpha_1(t)^6=-z\left(\frac{1-U}{1+U}\right)^6=-\frac{U}{(1+U)^6}=\varphi\bigl(-\varphi^{-1}(z)\bigr),
\]
so $q$ is the conjugate of $-z$ by $\varphi$, and hence $q(q(z))=z$. Moreover, with $\beta_{r_6}:=\beta_6$ given by the product condition above,
\[
A_1=\beta_{r_0},\qquad A_{j+1}=\beta_{r_0}\beta_{r_1}\cdots\beta_{r_j}\quad(j=1,\ldots,5),
\]
regarded as series in $z$. Since $u(h(t))=-u(t)$ means $U(q(z))=-U(z)$, each $\beta_r$ satisfies $\beta_r(z)\beta_r(q(z))=1$ as a series in $z$, and therefore $A_j(z)A_j(q(z))=1$ for every $j$. This agrees with Corollary~\ref{cor:another_descr}.

In other words, this example arises from conjugating $(1,-z)$ in the variable $z$ by a Riordan array whose second component is $\varphi(z)=\frac{z}{(1-z)^6}$. In Example~\ref{ex:ell6-new}, the M\"obius map $\frac{z}{1-z}$ is used instead, together with
\[
\left(\frac{1+(1-r)z}{1+z},\frac{z}{1+z}\right)(1,-z)\left(\frac{1}{1-rz},\frac{z}{1-z}\right)
=\left(\frac{1+(1-r)z}{1+(1+r)z},\ \frac{-z}{1+2z}\right),
\]
which gives a rational $q$ and rational $A_j$ in $z$. The present construction instead exhibits explicitly an $h$ of order $4$ and follows the pattern $\beta_j=\alpha_j\,\alpha_j(h^{\circ2})$ of Theorem~\ref{thm:case_2-new-2}.
\end{example}

\begin{example}\label{ex:ell6-new}
Let $\ell=6$ and $z=t^6$. For $r\in\bC$ put
\[
A^{(r)}(z)=\frac{1+(1-r)z}{1+(1+r)z},\qquad q(z)=\frac{-z}{1+2z}.
\]
As shown at the end of Example~\ref{ex:ell6-final}, $(A^{(r)},q)$ is the conjugate of $(1,-z)$ by $\left(\frac1{1-rz},\frac z{1-z}\right)$, hence a Riordan involution, and all of them share the second component $q$. Choosing $r_1,\ldots,r_6$ and $A_j=A^{(r_j)}$, Corollary~\ref{cor:construction} yields the $6$-tuple Riordan involutions
\[
R=\left(A_1(t^6);\ t\frac{A_2(t^6)}{A_1(t^6)},\ \ldots,\ t\frac{A_6(t^6)}{A_5(t^6)},\
-\frac{t\,A_1(t^6)}{(1+2t^6)\,A_6(t^6)}\right),
\]
since $q(t^6)/t^5=-t/(1+2t^6)$. Here $h(t)^6=f_1\cdots f_6=q(t^6)=-t^6/(1+2t^6)$, so $h(t)=\omega t(1+2t^6)^{-1/6}$ with $\omega^6=-1$; $R$ is non-diagonal because $q$ is not linear.

For instance, $(r_1,\ldots,r_6)=(0,1,-1,0,1,-1)$ gives $A^{(0)}=1$, $A^{(1)}=\frac1{1+2z}$, $A^{(-1)}=1+2z$, and
\[
R=\left(1;\ \frac{t}{1+2t^6},\ t(1+2t^6)^2,\ \frac{t}{1+2t^6},\ \frac{t}{1+2t^6},\ t(1+2t^6)^2,\ -\frac{t}{(1+2t^6)^2}\right)
\]
\[
=\left[\begin{array}{cccccccccccccc}
1&&&&&&&&&&&&&\\
0&1&&&&&&&&&&&&\\
0&0&1&&&&&&&&&&&\\
0&0&0&1&&&&&&&&&&\\
0&0&0&0&1&&&&&&&&&\\
0&0&0&0&0&1&&&&&&&&\\
0&0&0&0&0&0&-1&&&&&&&\\
0&-2&0&0&0&0&0&-1&&&&&&\\
0&0&2&0&0&0&0&0&-1&&&&&\\
0&0&0&0&0&0&0&0&0&-1&&&&\\
0&0&0&0&-2&0&0&0&0&0&-1&&&\\
0&0&0&0&0&2&0&0&0&0&0&-1&&\\
0&0&0&0&0&0&2&0&0&0&0&0&1&\\
0&4&0&0&0&0&0&4&0&0&0&0&0&1\\
\vdots&&&&&&&&&&&&&\ddots
\end{array}\right].
\]
We have checked that the $38\times38$ leading block of $R^2$ is the identity; the same holds for the generic choice $(r_1,\ldots,r_6)=(0,1,-1,2,\frac12,3)$.
\end{example}

\begin{remark}\label{rem:branch_d}
In this example the compositional order $d$ of $h$ depends on the branch of the $6$th root: for $\omega=i$ we get $h^{\circ2}(t)=-t$, i.e.\ $d=4$, whereas for $\omega=e^{i\pi/6}$ we get $h^{\circ2}(t)=e^{i\pi/3}t$, i.e.\ $d=12$. In general, replacing $h$ by $\zeta h$ with $\zeta^\ell=1$ does not change $R$ or the multiplication \eqref{eq:multipl}, but replaces $h^{\circ2}=\omega t$ by $\zeta^2\omega t$. Thus both admissible values $d\in\{4,12\}$ are realized by the \emph{same} involution, and $d$ itself is not an invariant of $R$. What is invariant is $q$ (with $q(t^\ell)=h(t)^\ell$) and $q'(0)=h'(0)^\ell$. This also yields a short proof of Lemma~\ref{lem:d_div_ell}: if $d\mid\ell$, then $q'(0)=h'(0)^\ell=1$; an involution $q\in\F_1$ with $q'(0)=1$ is $q(z)=z$ (if $q=z+cz^m+\cdots$ with $c\ne0$, then $q\circ q=z+2cz^m+\cdots\neq z$); then $A_j(z)A_j(z)=1$ gives $A_j=\pm1$ for all $j$, so $R$ is diagonal. In particular, every non-diagonal involution satisfies $q'(0)=h'(0)^\ell=-1$ (the converse fails, e.g.\ for the diagonal involutions with $\prod_i\delta_i=-1$, where $q(z)=-z$).
\end{remark}

\section{Remarks on conjugacy of involutions}

Suppose that $R=(g; f_1, f_2,\ldots, f_\ell)$ is a multi-Riordan involution such that $g_0=\delta_0$  and $f_{i0}=\delta_i$ for $i=1,2,\ldots,\ell$.
Since every Riordan involution is conjugate to a diagonal involution \cite{Ki}, it seems natural to ask whether it is also true in $\cM\cR$.
From Theorem~\ref{thm:diag_con_inv} (see also comment after Example~\ref{ex:1}) it follows that the diagonal involutions with $\delta=\sqrt[\ell]{\delta_1\cdots\delta_\ell}=1$ are conjugate only to themselves.

Let us consider general  case.
Suppose that $R=(g; f_1, f_2,\ldots, f_\ell)$ is a multi-Riordan involution conjugate to $D=(\delta_0;\delta_1t,\ldots,\delta_\ell t)$. Then, there exists $X=(x(t);y_1(t),\ldots,y_\ell(t))$ such that $X^{-1}RX=D$, which yields the following system of equations

\begin{equation}
\label{eq:conj_of_diag}
\begin{cases}
g(t)x\left(h(t)\right)=\delta_0x(t)\\
f_i(t)y_i\left(h(t)\right)=\delta_iy_i(t)h(t)\quad i=1,2,\ldots,\ell.\\
\end{cases}
\end{equation}

It can be observed that the first equation of Eq.~$(\ref{eq:conj_of_diag})$ is the same as the equation for the Riordan arrays case. More precisely, Riordan involution $\left(g(t),f(t)\right)$ is similar to $(\delta_0,\delta_1t)$ via $\left(x(t),y(t)\right)$ if and only if

\[
\begin{cases}
g(t)\cdot x\left(f(t)\right)=\delta_0\cdot x(t)\\
y\left(f(t)\right)=\delta_1\cdot y(t).\\
\end{cases}
\]

As it is known \cite{Ki} that the above system is always solvable, the first equation of $(\ref{eq:conj_of_diag})$ is solvable. Yet, for the other equations the problem is more complicated.

{\color{red}\uline{Correction (Proposition, Corollary and Example of the original version of this section).}
\uline{The original Proposition claimed that the equations (\ref{eq:conj_of_diag}$_2$) are solvable only if $h$ is an involution (here (\ref{eq:conj_of_diag}$_2$) denotes the second line of \eqref{eq:conj_of_diag}), and the subsequent Corollary claimed that a non-diagonal involution conjugate to a diagonal one forces $\ell$ odd and $h^{\circ2}=t$. Both statements are false. The error in the proof is the step ``$y_i(\omega t)=y_i(t)$'': since $y_i\in t\bC[[t^\ell]]$ and $\omega^\ell=1$, in fact $y_i(\omega t)=\omega\,y_i(t)$. With this correct relation, substituting $t\mapsto h(t)$ in (\ref{eq:conj_of_diag}$_2$) gives $f_i(h(t))\,y_i(t)=\delta_i\,y_i(h(t))\,t$, and multiplying by (\ref{eq:conj_of_diag}$_2$) yields only $f_i(t)f_i(h(t))=t\,h(t)$, which holds for every involution; so no restriction on $h$ follows. A counterexample to the Corollary: for $\ell=2$,}
\[
R=\left(\frac{1-t^2}{1+t^2};\ t,\ -t\right)=X^{-1}(1;t,-t)X,\qquad X=(1+t^2;t,t),
\]
\uline{is non-diagonal, $\ell$ is even, and $h(t)=it$ satisfies $h^{\circ2}=-t\neq t$. In fact, the conjugacy problem posed at the beginning of this section has a complete positive answer, given by the following new theorem (in blue), which replaces the original Proposition and Corollary.}}

{\color{blue}
\begin{theorem}\label{thm:conj_diag}
Every involution $R=(g;f_1,\ldots,f_\ell)$ in $\cM\cR$ is conjugate in $\cM\cR$ to its diagonal part
\[
D_R=\bigl(g(0);\ f_1'(0)\,t,\ f_2'(0)\,t,\ \ldots,\ f_\ell'(0)\,t\bigr).
\]
More precisely, let $(A_j(z),q(z))$, $j=1,\ldots,\ell$, be the Riordan involutions attached to $R$ by \eqref{eq:hats_defin}, and put $\varepsilon_j=A_j(0)\in\{\pm1\}$. If $q'(0)=1$, then $R=D_R$. If $q'(0)=-1$, put
\[
p(z)=\frac{z-q(z)}{2},\qquad B_j(z)=\bigl(\varepsilon_jA_j(z)\bigr)^{1/2}\quad(B_j(0)=1),
\]
and let $X\in\cM\cR$ be the array with these blocks, i.e.\ (see \eqref{eq:construction})
\[
X=\left(B_1(t^\ell);\ t\frac{B_2(t^\ell)}{B_1(t^\ell)},\ \ldots,\ t\frac{B_\ell(t^\ell)}{B_{\ell-1}(t^\ell)},\ \frac{p(t^\ell)B_1(t^\ell)}{t^{\ell-1}B_\ell(t^\ell)}\right).
\]
Then $X^{-1}RX=D_R$.
\end{theorem}

\begin{proof}
By the generalized direct sum rule, $Y\mapsto\bigl((C_1,r),\ldots,(C_\ell,r)\bigr)$, where $(C_j,r)$ are the blocks \eqref{eq:hats_defin} of $Y\in\cM\cR$, is an injective homomorphism of $\cM\cR$ into $\cR^\ell$. Its image consists of all $\ell$-tuples of Riordan arrays with a common second component: by the computation in the proof of Corollary~\ref{cor:construction}, the array
\[
\bigl(C_1(t^\ell);\,tC_2/C_1,\ldots,tC_\ell/C_{\ell-1},\,r(t^\ell)C_1/(t^{\ell-1}C_\ell)\bigr)
\]
has blocks $(C_j,r)$. (The involution hypothesis is not used there.) Hence it suffices to check the identity $RX=XD_R$ block by block.

Since $A_j(z)A_j(q(z))=1$, we have $A_j(0)^2=1$. Since $q\circ q=z$, we have $q'(0)=\pm1$. If $q'(0)=1$, then $q=z$ (see Remark~\ref{rem:branch_d}), so $A_j^2=1$, $A_j=\varepsilon_j$, and $R$ is diagonal, i.e.\ $R=D_R$. Let now $q'(0)=-1$. Then $p'(0)=1$, and
\[
p(q(z))=\frac{q(z)-z}{2}=-p(z).
\]
Moreover, $B_j(q)^2=\varepsilon_jA_j(q)=\varepsilon_j/A_j=\bigl(\varepsilon_jB_j/A_j\bigr)^2$, and both $B_j(q)$ and $\varepsilon_jB_j/A_j$ have constant term $1$, so $A_j\,B_j(q)=\varepsilon_jB_j$. Therefore
\[
(A_j,q)(B_j,p)=\bigl(A_jB_j(q),\,p(q)\bigr)=(\varepsilon_jB_j,\,-p)=(B_j,p)(\varepsilon_j,-z),\qquad j=1,\ldots,\ell .
\]
The blocks of $D_R$ are $(\varepsilon_j,-z)$: indeed, $g(0)=G(0)=\varepsilon_1$, $f_j'(0)=F_j(0)=\varepsilon_{j+1}/\varepsilon_j$ for $j<\ell$, and $f_\ell'(0)=F_\ell(0)=q'(0)\varepsilon_1/\varepsilon_\ell=-\varepsilon_1/\varepsilon_\ell$. Hence $RX=XD_R$.
\end{proof}

In particular, Kida's theorem \cite{Ki} extends verbatim from $\cR$ to $\cM\cR$.
}

\begin{remark}
\label{rem:involution_conjugacy_equations}
Suppose that $h\in\mathcal F_1$ is an involution, so that
\[
h^{\circ2}(t)=t.
\]
Consider a unit $q(t)\in\mathcal F_0$ satisfying
\[
q(t)q(h(t))=1.
\]
Then the functional equation
\[
y(h(t))=q(t)y(t)
\]
always has a solution $y\in\mathcal F_0$ over a field in which the
required square root of $q(t)$ exists. Indeed, choosing a formal
square root $q(t)^{1/2}$ and setting
\[
y(t)=q(t)^{-1/2},
\]
we obtain
\[
y(h(t))=q(h(t))^{-1/2}=q(t)^{1/2}=q(t)y(t).
\]

This observation applies directly to the conjugacy equations
\[
g(t)x(h(t))=\delta_0x(t)
\]
and
\[
f_i(t)y_i(h(t))=\delta_i y_i(t)h(t).
\]
For the first equation, put
\[
q_0(t)=\frac{\delta_0}{g(t)}.
\]
Since $g(t)g(h(t))=1$ and $\delta_0^2=1$, we have
\[
q_0(t)q_0(h(t))=1.
\]
Similarly, for the $i$th equation, put
\[
q_i(t)=\frac{\delta_i h(t)}{f_i(t)}.
\]
The involution condition
\[
f_i(t)f_i(h(t))=t h(t)
\]
together with $\delta_i^2=1$ and $h^{\circ2}(t)=t$ gives
\[
q_i(t)q_i(h(t))=1.
\]
Consequently, each of the individual conjugacy equations is formally
solvable.

Theorem~\ref{thm:conj_diag} shows that, for every involution (and without any assumption on $\ell$ or on $h$), these equations can be solved simultaneously so that $X=(x;y_1,\ldots,y_\ell)\in\cM\cR$.
\end{remark}

The following example illustrates Theorem~\ref{thm:conj_diag}.

\begin{example}
Consider an involution of the form from Example~\ref{ex:diag_family}
\[
R=\left(e^{\alpha_0t^3};\;
te^{(\alpha_1-\alpha_0)t^3},\;
te^{(\alpha_2-\alpha_1)t^3},\;
-t\,e^{(\alpha_0-\alpha_2)t^3}\right).
\]
For such $R$ Eq.~$(\ref{eq:conj_of_diag})$ become
\[
\begin{cases}
e^{\alpha_0t^3}x(-t)=x(t)\\
te^{(\alpha_1-\alpha_0)t^3}y_1(-t)=-ty_1(t)\\
te^{(\alpha_2-\alpha_1)t^3}y_2(-t)=-ty_2(t)\\
te^{(\alpha_0-\alpha_2)t^3}y_3(-t)=ty_3(t).\\
\end{cases}
\]
The first and the last equation of the above system have solutions of the form
\[
x(t)=e^{\frac{\alpha_0}2t^3+\sum_{k=1}^\infty x_{6k}t^{6k}},
\quad
y_3(t)=t\,e^{\frac{\alpha_0-\alpha_2}2t^3+\sum_{k=1}^\infty {}_3y_{6k}t^{6k}}.
\]
{\color{red}\uline{Correction.} \uline{The original text claimed that the second (and the third) equation is solvable only when $\alpha_0=\alpha_1$ (resp.\ $\alpha_1=\alpha_2$), so that $R$ would be conjugate to $(1;t,t,-t)$ only in the trivial case. This is wrong, because $y_1\in t\bC[[t^3]]$, i.e.\ $y_1(t)=tY(t^3)$ and $y_1(-t)=-tY(-t^3)$. Then the second equation becomes $e^{(\alpha_1-\alpha_0)t^3}Y(-t^3)=Y(t^3)$, i.e.\ $\ln Y(z)-\ln Y(-z)=(\alpha_1-\alpha_0)z$, which is solvable, e.g.\ by $Y(z)=e^{(\alpha_1-\alpha_0)z/2}$; the third equation is treated in the same way. Also, the factor $t$ was missing in the displayed solution $y_3$ above.}}

Hence, for \emph{all} $\alpha_0,\alpha_1,\alpha_2$,
\[
X^{-1}RX=(1;t,t,-t),\qquad X=\left(e^{\frac{\alpha_0}{2}t^3};\ te^{\frac{\alpha_1-\alpha_0}{2}t^3},\ te^{\frac{\alpha_2-\alpha_1}{2}t^3},\ te^{\frac{\alpha_0-\alpha_2}{2}t^3}\right)
\]
in accordance with Theorem~\ref{thm:conj_diag}. One may check that $RX=XD$.
\end{example}

\section{Multiple Riordan pseudo-involutions}

\begin{definition}\label{def:2.1}
Let $R=(g;f_1,f_2,\ldots,f_\ell)$ be a multiple Riordan array. We call $R$ a
\emph{pseudo-involution} if there exist
\[
\delta_1,\ldots,\delta_\ell\in\{\pm1\}
\]
such that
\[
\prod_{i=1}^{\ell}(\delta_i+1)=0, \qquad \prod_{i=1}^{\ell}\delta_i=-1,
\]
and
\[
R(1;\delta_1t,\delta_2t,\ldots,\delta_\ell t) = (g;\delta_1f_1,\ldots,\delta_\ell f_\ell)
\]
is an involution in $\mathcal{MR}$.
\end{definition}

\begin{remark}\label{rem:delta_product_one}
It is natural to ask what happens when $\prod_{i=1}^{\ell}\delta_i=1$ instead. Let
\[
R_\delta = R(1;\delta_1t,\ldots,\delta_\ell t),
\]
where
\[
\delta_i\in\{\pm1\}, \qquad \prod_{i=1}^{\ell}(\delta_i+1)=0.
\]
If $\prod_{i=1}^{\ell}\delta_i=1$, then, for $\ell\ge2$, the associated scalar $\delta=\sqrt[\ell]{\prod_{i=1}^{\ell}\delta_i}$ may be taken
to be $1$. Consequently, by the multiplication rule for multiple Riordan arrays,
\[
R_\delta^2 = \left( g(t)g(h(t)); \frac{f_1(t)}{h(t)}f_1(h(t)), \ldots, \frac{f_\ell(t)}{h(t)}f_\ell(h(t)) \right)=R^2,
\]
where $h(t)=\sqrt[\ell]{f_1(t)\cdots f_\ell(t)}$. Thus
$R_\delta^2=I$ if and only if $R^2=I$. Therefore, when $\ell\ge2$, the case $\prod_{i=1}^{\ell}\delta_i=1$ does not give a new class of pseudo-involutions: $R_\delta$ is an involution precisely when $R$ itself is an involution.

For $\ell=1$, the condition
\[
\prod_{i=1}^{\ell}(\delta_i+1)=0
\]
forces $\delta_1=-1$, and hence $\prod_{i=1}^{\ell}\delta_i=-1$. Thus the case
$\prod_{i=1}^{\ell}\delta_i=1$ does not occur when $\ell=1$.

Consequently, the condition $\prod_{i=1}^{\ell}\delta_i=-1$ in Definition \ref{def:2.1} isolates the genuinely nontrivial
pseudo-involution case, whereas the case $\prod_{i=1}^{\ell}\delta_i=1$ for $\ell\ge2$ reduces to ordinary involutions.

We also note that the choice of $(\delta_1,\ldots,\delta_\ell)$ need not be unique. For a fixed $\ell$, the number of sign sequences satisfying
\[
\prod_{i=1}^{\ell}(\delta_i+1)=0 \qquad\text{and}\qquad \prod_{i=1}^{\ell}\delta_i=-1
\]
is
\[
\sum_{\substack{0\leq j\leq\ell\\ j\ {\rm odd}}} \binom{\ell}{j}
= 2^{\ell-1}.
\]
Thus, when $\ell\ge1$, there are $2^{\ell-1}$ possible sign sequences
in Definition~\ref{def:2.1}.
\end{remark}

\begin{example}
For instance, when $\ell=1$,
\[
\left(\frac{1}{1-t},\frac{t}{1-t}\right)
\]
is a pseudo-involution. Indeed, taking $\delta_1=-1$, we have
\[
\left(\frac{1}{1-t},\frac{t}{1-t}\right)(1;-t)=\left(\frac{1}{1-t},-\frac{t}{1-t}\right),
\]
which is an involution in the classical Riordan group. Thus this
example is precisely the classical pseudo-involution.

For $\ell=2$, consider
\[
R=\left(\frac{1}{1-t^2};t,\frac{t}{1-t^2}\right).
\]
Taking $(\delta_1,\delta_2)=(-1,1)$ gives
\[
R(1;-t,t)=\left( \frac{1}{1-t^2}; -t, \frac{t}{1-t^2}\right),
\]
which is an involution. Since $\delta_1\delta_2=-1$, $R$ is a pseudo-involution according to Definition~\ref{def:2.1}.
The alternative choice $(\delta_1,\delta_2)=(1,-1)$ also has product $-1$ and gives another involution:
\[
R(1;t,-t)=\left( \frac{1}{1-t^2}; t, -\frac{t}{1-t^2}\right).
\]

Clearly, $R(1;-t,-t)$ is not an involution because
\[
(R(1;-t,-t))^2=R^2\not= I.
\]
\end{example}

\begin{example}
Consider a particular situation.  Let $R=(g(t);f_1(t),\ldots,f_\ell(t))$ and let $S=(1;-t,\ldots,-t)$ with $\ell$ odd (so that $\prod_i\delta_i=(-1)^\ell=-1$; for even $\ell$, $(RS)^2=R^2$ by Remark~\ref{rem:delta_product_one}). Writing
\[
h(t)=\sqrt[\ell]{f_1(t)\cdots f_\ell(t)},
\]
the multiplication rule for multiple Riordan arrays gives
\[
RS = \left( g(t); -f_1(t),\ldots,-f_\ell(t) \right).
\]
Although this has the formal appearance of changing the signs of all components, it should not be identified with scalar multiplication of the corresponding matrix by $-1$.  Indeed, in the classical case,
\[
(g,-f)_{n,k} = [t^n]g(t)(-f(t))^k = (-1)^{k}[t^n]g(t)f(t)^k,
\]
so the columns are multiplied by alternating signs rather than all matrix entries being multiplied by $-1$.

More importantly, the pseudo-involution condition is
\[
(RS)^2=I,
\]
or, equivalently, since $S^2=I$,
\[
RSR=S.
\]
This is different from the ordinary involution condition
\[
R^2=I.
\]
In terms of the generating functions, the former involves composition with the sign-changed associated series, whereas the latter involves composition with the original associated series.  In particular, the conditions
\[
g(t)g(-h(t))=1
\]
and
\[
g(t)g(h(t))=1
\]
are generally distinct.  Likewise, for the $i$-th generating function, the substitution of $-h(t)$ cannot in general be replaced by a simple change of sign, since
\[
f_i(-h(t))\neq -f_i(h(t))
\]
unless additional parity assumptions are imposed on $f_i$.

Thus the pseudo-involution condition does not, in general, reduce to the ordinary involution condition.

The classical Pascal array provides a simple counterexample.  Namely,
\[
P= \left( \frac{1}{1-t},\frac{t}{1-t} \right)
\]
is not an involution, since $P^2\neq I$, but
\[
PS = \left( \frac{1}{1-t},-\frac{t}{1-t} \right)
\]
is an involution.  Hence $P$ is a pseudo-involution but not an involution.  This phenomenon persists in the multiple Riordan setting and shows that the two notions should not be identified in general.
\end{example}

It is useful to examine how pseudo-involutions behave under the
substitution $t\mapsto -t$.  Let
\[
R=(g(t);f_1(t),f_2(t),\ldots,f_\ell(t))
\]
and define
\[
R'=
\left(
g(-t);f_1(-t),f_2(-t),\ldots,f_\ell(-t)
\right).
\]
Suppose that $R$ is a pseudo-involution.  Thus, for some
$\delta_1,\ldots,\delta_\ell\in\{\pm1\}$,
\[
\prod_{i=1}^{\ell}(\delta_i+1)=0,
\qquad
\prod_{i=1}^{\ell}\delta_i=-1,
\]
and
\[
R(1;\delta_1t,\ldots,\delta_\ell t)
\]
is an involution.

For even $\ell$, under the substitution $t\mapsto -t$, the signs of all the
$f_i$'s are reversed and $g(-t)=g(t)$.  Consequently, the corresponding sign sequence
is
\[
(-\delta_1,\ldots,-\delta_\ell),
\]
whose product is
\[
\prod_{i=1}^{\ell}(-\delta_i)
=
(-1)^\ell\prod_{i=1}^{\ell}\delta_i
=
(-1)^{\ell+1}.
\]

Let $J=\mathrm{diag}((-1)^n)_{n\ge0}$ and $S_-=(1;-t,\ldots,-t)$. Column $k$ of $JRJ$ is $(-1)^k$ times column $k$ of $R$ evaluated at $-t$, so $JRJ=(g(-t);-f_1(-t),\ldots,-f_\ell(-t))$, i.e.\ $R'=(JRJ)S_-$. Since $JS_\delta J=S_\delta$, $JRJ$ is a (pseudo-)involution if and only if $R$ is. Hence $R'S_{\delta'}=(JRJ)S_{-\delta'}$, where $\prod_i(-\delta_i')=(-1)^\ell\prod_i\delta_i'$. Using Proposition~\ref{pro:pseudo_blocks} (the sign sequence may be chosen freely among those with product $-1$), we get: for even $\ell$, $R'$ is a pseudo-involution if and only if $R$ is; for odd $\ell$ (including $\ell=1$), $R'$ is an involution if and only if $R$ is a pseudo-involution, and $R'$ is a pseudo-involution if and only if $R$ is an involution. So the conclusions below remain valid.

This gives the following parity distinction.

\begin{remark}\label{rem:parity_pseudo}
Let
\[
R=(g(t);f_1(t),\ldots,f_\ell(t))
\]
be a pseudo-involution, and put
\[
R'
=
(g(-t);f_1(-t),\ldots,f_\ell(-t)).
\]

If $\ell$ is even, then
\[
\prod_{i=1}^{\ell}(-\delta_i)=-1.
\]
Hence $R'$ is again a pseudo-involution.

If $\ell$ is odd, then
\[
\prod_{i=1}^{\ell}(-\delta_i)=1.
\]
Thus the transformed array $R'$ falls into the complementary
case.  For $\ell\ge2$, this is precisely the case which, by the
remark following Definition~\ref{def:2.1}, reduces to ordinary
involutions.

In particular, for odd $\ell\ge3$, if $R$ is a pseudo-involution, then
$R'$ is an involution.  Conversely, if $R'$ is an involution
and the corresponding sign sequence has product $1$, then $R$ is a
pseudo-involution.

Thus, when $\ell$ is even, the substitution $t\mapsto -t$ preserves
the class of pseudo-involutions. When $\ell$ is odd and $\ell\ge3$,
the substitution $t\mapsto -t$ transforms a pseudo-involution into an
ordinary involution, and conversely, provided the corresponding sign
sequence has product $1$.
\end{remark}

Note that the behavior of pseudo-involutions under the substitution $t\mapsto -t$ depends on the parity of $\ell$.  This is analogous to the phenomenon observed in \cite[Prop. 2]{CN} for classical pseudo-involutions.

\begin{proposition}
Let $R=\left(g(t);f_1(t),f_2(t),\ldots,f_\ell(t)\right)$ be a multiple Riordan array, and define $R'=\left(g(-t);f_1(-t),f_2(-t),\ldots,f_\ell(-t)\right)$. Then, for even $\ell$ $R$ is a pseudo-involution if and only if $R'$ is a pseudo-involution. For odd $\ell\ge3$, the substitution $t\mapsto -t$ transforms a pseudo-involution into the corresponding
ordinary-involution case, and conversely.
\end{proposition}

Since $S_\delta=(1;\delta_1t,\ldots,\delta_\ell t)$ has no $\delta_0$, the compression of $RS_\delta=(g;\delta_1f_1,\ldots,\delta_\ell f_\ell)$ is obtained from \eqref{eq:hats_defin} by $F_i\mapsto\delta_iF_i$, i.e.
\[
A_j\ \longmapsto\ \delta_1\cdots\delta_{j-1}A_j,\qquad q\ \longmapsto\ \Bigl(\prod_{i=1}^\ell\delta_i\Bigr)q=-q .
\]
So the Riordan involutions are $(A_1,-q),(\delta_1A_2,-q),\ldots,(\delta_1\cdots\delta_{\ell-1}A_\ell,-q)$; the second component is $-q$ in all of them. Moreover, a sign in the first component is irrelevant, since $(\epsilon A)(\epsilon A(-q))=A\,A(-q)$ for $\epsilon=\pm1$. Hence we obtain:

\begin{proposition}\label{pro:pseudo_blocks}
A multiple Riordan array $R=(g;f_1,\ldots,f_\ell)$ is a pseudo-involution if and only if each of the Riordan arrays $(A_j(z),q(z))$, $j=1,\ldots,\ell$, defined by \eqref{eq:hats_defin}, is a pseudo-involution in $\cR$, i.e.\ $(A_j,-q)$ is an involution. In particular, if $R$ is a pseudo-involution with respect to one sign sequence with $\prod_i\delta_i=-1$, then it is a pseudo-involution with respect to all $2^{\ell-1}$ such sequences.
\end{proposition}

\noindent For example, for $R=\left(\frac{1}{1-t^2};t,\frac{t}{1-t^2}\right)$ ($\ell=2$) we get $A_1=A_2=\frac1{1-z}$ and $q=\frac{z}{1-z}$, i.e.\ both blocks are the Pascal matrix, the classical pseudo-involution; this explains why both choices $(\delta_1,\delta_2)=(-1,1),(1,-1)$ work in the example after Definition~\ref{def:2.1}.

Similarly to the case of Riordan involutions, multiple Riordan
pseudo-involutions also possess a palindromic property.

\begin{remark}
\label{rem:palindromic_pseudo}
Suppose that $R_1$ and $R_2$ are pseudo-involutions with respect to the
same diagonal array
\[
S_\delta=(1;\delta_1t,\ldots,\delta_\ell t),
\]
where
\[
\delta_i\in\{\pm1\},\qquad \prod_{i=1}^{\ell}(\delta_i+1)=0, \qquad \prod_{i=1}^{\ell}\delta_i=-1.
\]
Then
\[
R_1R_2R_1
\]
is also a pseudo-involution with respect to $S_\delta$.
\end{remark}

\begin{proof}
Since $R_1$ and $R_2$ are pseudo-involutions with respect to the same
diagonal array $S_\delta$, we have
\[
(R_1S_\delta)^2=I, \qquad (R_2S_\delta)^2=I.
\]
Since $S_\delta^2=I$, it follows that
\[
R_i^{-1}=S_\delta R_iS_\delta, \qquad i=1,2.
\]
Therefore,
\[
\begin{aligned}
(R_1R_2R_1)^{-1} &=R_1^{-1}R_2^{-1}R_1^{-1}\\ &=(S_\delta R_1S_\delta) (S_\delta R_2S_\delta) (S_\delta R_1S_\delta)\\
&=S_\delta R_1R_2R_1S_\delta.
\end{aligned}
\]
Hence
\[
(R_1R_2R_1)S_\delta (R_1R_2R_1)S_\delta =I.
\]
Thus
\[
\bigl((R_1R_2R_1)S_\delta\bigr)^2=I,
\]
which proves that $R_1R_2R_1$ is a pseudo-involution with respect to
the same diagonal array $S_\delta$.
\end{proof}

%%%%%%%%%%%%%%%%%%%%%%%%%%%%%%%%%%%%%%%5

\section{Involutions and pseudo-involutions of the multiple almost-Riordan group}

From \eqref{1.14m}, we obtain a connection between involutions in the multiple Riordan group and involutions in the multiple almost-Riordan group.

\begin{theorem}\label{thm:3.1}
Let $A=(a|\,g;f_1,f_2,\ldots,f_\ell)$ be a multiple almost-Riordan array with $a(0)~=~1$, and put $h=\sqrt[\ell]{f_1f_2\cdots f_\ell}$.
Then $A$ is an involution in ${\mathcal M} a{\mathcal R}$ if and only if $(g;f_1,f_2,\ldots,f_\ell)$ is an involution in ${\mathcal M}{\mathcal R}$ and

\begin{equation}\label{3.1}
f_\ell(t)\bigl(a(t)-1\bigr)+t g(t)\bigl(a(h(t))-1\bigr)=0.
\end{equation}
Equivalently, $A$ is an involution if and only if
\[
g(t)g(h(t))=1,\qquad \frac{f_i(t)}{h(t)}f_i(h(t))=t, \qquad i=1,\ldots,\ell,
\]
and \eqref{3.1} holds.
\end{theorem}

\begin{proof}
Using the multiplication formula in \eqref{3.6} together with \eqref{1.14m}, and using $a(0)=1$, we obtain
\[
\begin{aligned}
A^2 &= \left[
\begin{matrix}
1&0\\[2mm]
\displaystyle
\frac{a(t)-1}{t} +\frac{g(t)}{f_\ell(t)} \bigl(a(h(t))-1\bigr) &
\left( g(t)g(h(t)), \frac{f_1(t)}{h(t)}f_1(h(t)), \ldots, \frac{f_\ell(t)}{h(t)}f_\ell(h(t)) \right)
\end{matrix}
\right].
\end{aligned}
\]
Thus $A^2=I$ precisely when the lower-right block is the identity multiple Riordan array and the lower-left entry vanishes.  These conditions are exactly the displayed equations and \eqref{3.1}.
\end{proof}

\begin{example}\label{exa_almost_1}
Consider multiple Riordan involution $\hat R=\left(1;-te^{t^3},te^{2t^3},te^{-3t^3}\right)$ from Example~\ref{exa_2.13}. Here $h(t)=-t$ and $f_3(t)=te^{-3t^3}$, so \eqref{3.1} reads
\[
e^{-3t^3}\bigl(a(t)-1\bigr)+\bigl(a(-t)-1\bigr)=0.
\]
Writing $a(t)-1=e^{\frac32t^3}w(t)$, this is equivalent to $w(-t)=-w(t)$. Hence the solutions are exactly $a(t)=1+e^{\frac 32t^3}w(t)$ with $w\in t^3\bC[[t^6]]$ arbitrary, and for any such $a$ the array $\hat R_\alpha=\left(a(t)|1;-te^{t^3},te^{2t^3},te^{-3t^3}\right)$ is a multiple almost-Riordan involution. 

\[
\begin{array}{rl}
\hat R_\alpha& =\left(1+t^3e^{\frac 32t^3}\,|\,1;-te^{t^3},te^{2t^3},te^{-3t^3}\right)\\
& =\begin{bmatrix}
1&&&&&&&&&\\
0&1&         &  &  &        & & &  &\\
0&0&-1       &  &  &        & & &  &\\
1&0&0        &-1&  &        & & &  &\\
0&0&0        &0 &-1&        & & &  &\\
0&0&-1&0 &0 &1       & & &  &\\
\frac 32&0&0        &-3&0 &0       &1& &  &\\
0&0&0        &0 &0 &0       &0&1&  &\\
0&0&-\frac 12&0 &0 &1&0&0&-1&\\
\vdots&&&&&&&&\ddots\\
\end{bmatrix}
\end{array}
\]
satisfies $\hat R_\alpha^2=I$.
\end{example}

If $\ell=1$, the multiple almost-Riordan array reduces to an almost-Riordan array $(a|g;f)$, where $a,g\in\mathcal F_0$ and $f\in\mathcal F_1$. In this case, Theorem~\ref{thm:3.1} reduces to the following classical statement.

\begin{corollary}\label{cor:3.4}
An almost-Riordan array $(a|g;f)$ with $a(0)=1$ is an involution if and only if $(g,f)$ is an involution in the Riordan group and
\begin{equation}\label{3.4}
f(t)(a(t)-1)+tg(t)(a(f(t))-1)=0.
\end{equation}
\end{corollary}

\begin{proof}
From \eqref{1.14} and \eqref{1.15} and note $a(0)=1$, we have

\begin{align*}
(a|g,f)^2=&\left( \left. a+\frac{tg}{f}(a(f)-1)\right |\,gg(f), f(f)\right)\\
=&\left( \left. a+\frac{tg}{f}(a(f)-1)\right |\,1,t\right)\\
=&\left( \begin{matrix} 1 & 0\\ \frac{a-1}{t}+\frac{g}{f}(a(f)-1) & (1,t) \end{matrix}\right),
\end{align*}
which implies that $(a|g,f)^2=(1|1,t)$ by noticing \eqref{3.4}.
\end{proof}

We next record the corresponding statement when $a(0)=-1$.

\begin{proposition}\label{prop:a-minus-one}
Let $A=(a|\,g;f_1,f_2,\ldots,f_\ell)$ be a multiple almost-Riordan array with $a(0)=-1$, and put $h=\sqrt[\ell]{f_1f_2\cdots f_\ell}$. Then $A$ is an involution in ${\mathcal M} a{\mathcal R}$ if and only if  $(g;f_1,f_2,\ldots,f_\ell)$ is an involution in ${\mathcal M} {\mathcal R}$ and

\begin{equation}\label{3.1-alt}
\bigl(1+a(t)\bigr)f_\ell(t)-t g(t)\bigl(a(h(t))+1\bigr)=0.
\end{equation}

\end{proposition}

\begin{proof}
The lower-right block is the identity exactly when
\[
g(t)g(h(t))=1,\qquad \frac{f_i(t)}{h(t)}f_i(h(t))=t, \qquad i=1,\ldots,\ell.
\]
For the lower-left entry, the general expression is

\[
a(t)a(0)+\frac{tg(t)}{f_\ell(t)}\bigl(a(h(t))-a(0)\bigr).
\]
Since $a(0)=-1$, this becomes
\[
-a(t) +\frac{tg(t)}{f_\ell(t)} \bigl(a(h(t))+1\bigr).
\]
After equating the latter with $1$ and multiplication by $f_\ell(t)$, we obtain
\[
f_\ell(t)(1+a(t)) -t g(t)(a(h(t))+1)=0,
\]
which proves the proposition.
\end{proof}

\begin{example}
Similarly as in Example~\ref{exa_almost_1} for multiple Riordan involution $\hat R=\left(1;-te^{t^3},te^{2t^3},te^{-3t^3}\right)$ any series $a$ of the form $a(t)=-1+e^{\frac 32t^3}w(t)$ with $w\in t^6\bC[[t^6]]$ (for instance $w=t^6$) satisfies $(\ref{3.1-alt})$, so that the array $\hat R_\alpha=\left(a(t)|1;-te^{t^3},te^{2t^3},te^{-3t^3}\right)$ is a multiple almost-Riordan involution.
\end{example}

Since
\[
a(t)=\widehat a(t^\ell),
\]
the preceding result admits the following decomposition.

\begin{corollary}\label{cor:almost-decomposition}
Let
\[
R=(a|\,g;f_1,\ldots,f_\ell),
\qquad  a(t)=\widehat a(t^\ell),
\]
and let $q, A_1,\ldots, A_\ell$ be defined as in \eqref{eq:hats_defin}.  Then $R$ is an involution in ${\mathcal M} a{\mathcal R}$ if and only if $(g;f_1,\ldots,f_\ell)$ is an involution in ${\mathcal M} {\mathcal R}$ and $\left( \widehat a \middle| A_\ell; q \right)$ is an involution in the almost-Riordan group $a{\mathcal R}$.
\end{corollary}

\begin{proof}
By Theorem~\ref{thm:3.1}, the involution of $R$ is equivalent to the
involution conditions for $(g;f_1,\ldots,f_\ell)$ together with
\[
f_\ell(t)(a(t)-1) +t g(t)(a(h(t))-1)=0.
\]
Under the decomposition $a(t)=\widehat a(t^\ell)$, this is precisely
the lower-left condition for the associated almost-Riordan array $\left( \widehat a \middle| A_\ell; q \right)$. Hence the two assertions are equivalent.

In detail: with $z=t^\ell$, $g=A_1(z)$, $f_\ell=tF_\ell(z)=t\,\frac{q(z)A_1(z)}{zA_\ell(z)}$ and $a(h(t))=\widehat a(h(t)^\ell)=\widehat a(q(z))$, condition \eqref{3.1} divided by $t\,A_1(z)/A_\ell(z)$ becomes
\[
\frac{q(z)}{z}\bigl(\widehat a(z)-1\bigr)+A_\ell(z)\bigl(\widehat a(q(z))-1\bigr)=0
\]
if and only if
\[
q(z)\bigl(\widehat a(z)-1\bigr)+zA_\ell(z)\bigl(\widehat a(q(z))-1\bigr)=0,
\]
which is exactly the condition $f(a-1)+tg\,(a(f)-1)=0$ (Theorem~\ref{thm:3.1} with $\ell=1$) for the almost-Riordan array $(\widehat a\,|\,A_\ell;q)$; and $(A_\ell,q)$ is an involution because $(g;f_1,\ldots,f_\ell)$ is. Structurally: since column $k\ge1$ of $(a|g;f_1,\ldots,f_\ell)$ is $t$ times column $k-1$ of $(g;f_1,\ldots,f_\ell)$, the entries in rows and columns $\equiv0\pmod\ell$ are $d_{u\ell,0}=[z^u]\widehat a(z)$ and $d_{u\ell,v\ell}=[z^{u-1}]A_\ell(z)q(z)^{v-1}$ ($v\ge1$), i.e.\ they form exactly the almost-Riordan array $(\widehat a\,|\,A_\ell;q)$ in the variable $z$.
\end{proof}

\begin{example}
For any Riordan involution $(g(t),f(t))$, the array
\[
\left(\frac{t g(t)}{f(t)} \middle| g(t),f(t)\right)
\]
is an almost-Riordan involution; see \cite[Proposition 6]{Ba_Pa}. Taking the Riordan involutions
\[
\left( \frac{1+3t}{(1-t)(1+2t)},-\frac{t}{1+2t} \right), \qquad
\left( \frac{1+4t}{(1-2t)(1+2t)},-\frac{t}{1+2t} \right),
\]
we obtain
\[
\left( -\frac{1+3t}{1-t} \middle| \frac{1+3t}{(1-t)(1+2t)},-\frac{t}{1+2t} \right)
\]
and, after the double decomposition,
\[
\left( -\frac{1+3t^2}{1-t^2} \middle| \frac{1+4t^2}{(1-2t^2)(1+2t^2)}; \frac{t(1+3t^2)(1-2t^2)}{(1-t^2)(1+4t^2)},
-\frac{t(1-t^2)(1+4t^2)}{(1+3t^2)(1-2t^2)(1+2t^2)}\right).
\]
\end{example}

We have a similar description for multiple almost-Riordan pseudo-involutions.

\begin{theorem}\label{thm:3.2}
Let
\[
R_a=(a|\,g;f_1,f_2,\ldots,f_\ell)
\]
be a multiple almost-Riordan array with $a(0)=1$. Then $R_a$ is a pseudo-involution in $\mathcal{M}a\mathcal{R}$ if and only if the multiple Riordan array
\[
R=(g;f_1,f_2,\ldots,f_\ell)
\]
is a pseudo-involution in $\mathcal{MR}$ and
\begin{equation}\label{3.2}
\delta_\ell f_\ell(t)\bigl(a(t)-1\bigr)
+t g(t)\bigl(a(\delta h(t))-1\bigr)=0,
\end{equation}
where
\[
h(t)=\sqrt[\ell]{f_1(t)f_2(t)\cdots f_\ell(t)}
\]
and
\[
\delta=\sqrt[\ell]{\delta_1\delta_2\cdots\delta_\ell}.
\]
Here
\[
\delta_1\delta_2\cdots\delta_\ell=-1.
\]

Equivalently, $R_a$ is a pseudo-involution if and only if
\eqref{3.2} holds and
\[
g(t)g(\delta h(t))=1,
\qquad
\frac{\delta_i f_i(t)}{\delta h(t)}
f_i(\delta h(t))=t,
\qquad i=1,\ldots,\ell.
\]
\end{theorem}

\begin{proof}
By the multiplication formulas for multiple almost-Riordan arrays and multiple Riordan arrays, and using $a(0)=1$, we obtain
\begin{align*}
&\left[
(a|\,g;f_1,\ldots,f_\ell)
(1|\,1;\delta_1t,\ldots,\delta_\ell t)
\right]^2\\
&=
(a|\,g;\delta_1f_1,\ldots,\delta_\ell f_\ell)^2\\
&=
\left[
\begin{matrix}
1&0\\[2mm]
\displaystyle
\frac{a-1}{t}
+\frac{g}{\delta_\ell f_\ell}
\bigl(a(\delta h)-1\bigr)
&
\displaystyle
\left(
g g(\delta h),
\frac{\delta_1f_1}{\delta h}f_1(\delta h),
\ldots,
\frac{\delta_\ell f_\ell}{\delta h}f_\ell(\delta h)
\right)
\end{matrix}
\right].
\end{align*}

Therefore this square is the identity if and only if
\[
g(t)g(\delta h(t))=1
\]
and
\[
\frac{\delta_i f_i(t)}{\delta h(t)}
f_i(\delta h(t))=t,
\qquad i=1,\ldots,\ell,
\]
together with
\[
\frac{a(t)-1}{t}
+\frac{g(t)}{\delta_\ell f_\ell(t)}
\bigl(a(\delta h(t))-1\bigr)=0.
\]
Multiplying the last equation by $\delta_\ell t f_\ell(t)$ gives
\eqref{3.2}. This proves the result.
\end{proof}

\begin{corollary}\label{cor:3.5}
An almost-Riordan array $(a|g,f)$ with $a(0)=1$ is a pseudo-involution, or equivalently, $(a|g,f)(1|1, -t)=(a|g,-f)$ is an involution, if and only if $(g,f)$ is a pseudo-involution in ${\cR}$, or equivalently, $(gg(-f), -f(-f))=(1,t)$, and

\begin{equation}\label{3.5}
-f(a-1)+tg(a(-f)-1)=0.
\end{equation}
\end{corollary}
\begin{proof}
From \eqref{1.14} and \eqref{1.15} and note $a(0)=1$, we have

\begin{align*}
(a|g,-f)^2=&\left( \left. a+\frac{tg}{-f}(a(-f)-1)\right |\,gg(-f), -f(-f)\right)\\
=&\left( \left. a+\frac{tg}{-f}(a(-f)-1)\right |\,1,t\right)\\
=&\left( \begin{matrix} 1 & 0\\ \frac{a-1}{t}-\frac{g}{f}(a(-f)-1) & (1,t) \end{matrix}\right).
\end{align*}
By using \eqref{3.5}, we obtain $(a|g,-f)^2=(1|1,t)$. 
\end{proof}

\begin{definition}\label{def:Bell_multiple}
Let $1\le i\le\ell$. A multiple almost-Riordan array $R_a=(a|\,g;f_1,\ldots,f_\ell)$ is called an \emph{$i$th Bell type} multiple almost-Riordan array if $f_i=tg$; the corresponding multiple Riordan array $(g;f_1,\ldots,f_{i-1},tg,f_{i+1},\ldots,f_\ell)$ is called an \emph{$i$th Bell type} multiple Riordan array. For $\ell=1$ both notions reduce to the classical Bell type, $f=tg$. In terms of \eqref{eq:hats_defin}, $R_a$ is of $\ell$th Bell type if and only if $q(z)=zA_\ell(z)$, i.e.\ the Riordan array $(A_\ell,q)$ is of Bell type.
\end{definition}

For $\ell$th Bell type multiple almost-Riordan arrays (Definition~\ref{def:Bell_multiple}), we have the following result.

\begin{theorem}\label{thm:3.3}
An $\ell$th Bell type multiple almost-Riordan array $(a|\,g; f_1,\ldots, f_\ell)$ with $a(0)=1$ and $f_\ell =tg$ is a pseudo-involution in ${\cM}a{\cR}$, if and only if the $\ell$th Bell multiple Riordan array
$(g;f_1,\ldots, f_\ell)$, $f_\ell=tg$ is a pseudo-involution in ${\cM}{\cR}$ and

\begin{equation}\label{3.3}
\delta_\ell (a-1)+a(\delta h)-1=0.
\end{equation}

In other words, $(a|\,g;f_1,f_2,\ldots, f_\ell)$ with $f_\ell =tg$ and $a(0)=1$ is a pseudo-involution if and only if it satisfies \eqref{3.3} and

\[
gg(\delta h)=1\quad \mbox{and}\quad \frac{\delta_i f_i}{\delta h}f_i(\delta h)=t
\]
for $i=1,2,\ldots, \ell$.
\end{theorem}

\begin{proof}
From \eqref{eq:multipl} and \eqref{1.14m} and note $a(0)=1$ and $f_\ell =tg$, we have

\begin{align*}
&((a|\,g;f_1,f_2,\ldots, f_\ell)(1|\, 1; \delta_1t, \delta_2 t,\ldots, \delta_\ell t))^2\\
=&(a|\, g; \delta_1 f_1, \delta_2 f_2,\ldots, \delta_\ell f_\ell)^2\\
=&\left[ \begin{matrix} 1 & 0\\ \frac{a-1}{t} +\frac{1}{\delta_\ell t }(a(\delta h)-1)& \left(gg(\delta h),  \frac{\delta_1 f_1}{\delta h}f_1(\delta h), \frac{\delta_2 f_2}{\delta h}f_2(\delta h), \ldots, \frac{\delta_\ell f_\ell}{\delta h}f_\ell (\delta h)\right) \end{matrix}\right],
\end{align*}
which implies that

\[
((a|\,g;f_1,f_2,\ldots, f_\ell)(1|\, 1; \delta_1t, \delta_2 t,\ldots, \delta_\ell t))^2=(1|\, 1, t,\ldots, t)
\]
by noticing \eqref{3.3} and the assumption.
\end{proof}

Cheon, Jin, Kim, and Shapiro \cite{CJKS} (see also in Burlachenko \cite{Bur} and Phulara and Shapiro \cite{PS}) shows that a Riordan matrix $(g,f)$ is a Bell type pseudo-involution, i.e., $f=zg$ and $(g,-f)^2=(1,t)$, if and only if there exists a $B$-sequence, $\tilde B=(\tilde b_0, \tilde b_1, \tilde b_2,\ldots)$, characterizes all entries of a Riordan matrix, which is defined by

\be\label{6.5}
d_{n+1,k}= d_{n,k-1}+\sum_{j\geq 0}{\tilde b}_jd_{n-j,k+j}
\ee
for $k\geq 0$, where $d_{n,-1}=0$, $n\geq 0$. 

\begin{theorem}\label{thm:3.6}
A Bell type almost-Riordan array $(a|g,f)$ with $a(0)=1$ and $f=tg$ is a pseudo-involution, or equivalently, $(a|g,f)(1|1, -t)=(a|g,-f)$ is an involution, if and only if $(g,f)$ has a $B$-sequence, and

\begin{equation}
a=a(-f).
\end{equation}
\end{theorem}

\begin{proof}
From \eqref{1.14} and \eqref{1.15} and note $tg=f$, we have

\begin{align*}
(a|g,-f)^2=&\left( \left. a+\frac{tg}{-f}(a(-f)-1)\right |\,gg(-f), -f(-f)\right)\\
=&\left( \left. a-a(-f)+1\right |\,gg(-f), -f(-f)\right)\\
=&\left( \begin{matrix} 1 & 0\\ (a-a(-f))/t & (gg(-f),-f(-f)) \end{matrix}\right).
\end{align*}
From Theorem 2.2 of \cite{CJKS}, we know that $(gg(-f), -f(-f))$ with $tg=f$ equals to $(1,t)$
if and only if $(g,f)$ has a $B$-sequence. Hence, $(a|g,-f)^2=(1|1,t)$ if and only if $(g,f)$ has
a $B$-sequence and $a-a(-f)=0$, which completes the proof.
\end{proof}

\section{Acknowledgment}
The authors would like to express their thanks to Luis Felipe Prieto Mart\'inez for his valuable suggestions.


\begin{thebibliography}{99}
\bibitem{Ah} L.V. Ahlforst, Complex Analysis. 2nd Ed., Maidenhead, Berkshire: McGraw'Hill Publishing Comp., 1966.

\bibitem{Barry16}
P.~Barry, On the group of almost-Riordan arrays (2016), arXiv:1606.05077.

\bibitem{Ba}
P. Barry, The triple Riordan group, arXiv:2412.05461v1[math.CO] 6 Dec 2024.

\bibitem{Ba_Pa}
P. Barry, N. Pantelidis, On pseudo-involutions, involutions and quasi-involutions in the group of almost Riordan arrays, J. Algebr. Comb. 54(2) (2021), 399-423.

\bibitem{BHP}
P. Barry, T.-X. He and N. Pantelidis, The quasi-Riordan group and the almost-Riordan group, manuscript in preparation.

\bibitem{Bre} T. Brewer, Algebraic Properties of Formal Power Series Composition (2014), University of Kentucky, Dissertation.

\bibitem{Bur}
E. V. Burlachenko, $B$-expansion of pseudo-involution in the Riordan group, arXiv:1707.00900.

\bibitem{CN}
N.T. Cameron, A. Nkwanta, On some (pseudo) involutions in the Riordan group, J. Integer Seq. 8(3), Article ID 05.3.7.

\bibitem{CJKS}
G.-S. Cheon, S.-T. Jin, H. Kim, and L. W. Shapiro, Riordan group involutions and the $\Delta$-sequence, {\it Discrete Appl. Math.} 157 (2009), no. 8, 1696--1701.

\bibitem{CB} R.V. Churchill, J.W. Brown, Complex variables and applications. 4th. Ed., New York etc.: McGraw-Hill Book Company. X, 1984.

\bibitem{Coh} M. Cohen, Elements of finite order in the group of formal power series under composition, arXiv:1804.00059 (2018).

\bibitem{Coh_2} M.M. Cohen, Elements of finite order in the Riordan group and their eigenvectors, Linear Algebra Appl. 602 (2020), 264-280.

\bibitem{DSW}
D.E. Davenport, L.W. Shapiro, L.C. Woodson, The double Riordan group, Electron. J. Comb. 18(2) (2011), Research Paper P33.

\bibitem{H8}
T.-X. He, The double almost-Riordan arrays and their sequence characterization, compression, and total positivity, {\it Enumer. Comb. Appl.} 6 (2026), no. 4,
Paper No. S2R26, 14 pp.

\bibitem{H7}
T.-X. He, The double almost-Riordan group, {\it Linear Algebra Appl.} 705 (2025), 50--88.

\bibitem{H6}
T.-X. He, Multiple almost-Riordan arrays and the multiple almost-Riordan group, {\it Comm. Algebra}, https://doi.org/10.1080/00927872.2026.2702014.

\bibitem{He_2025}
T.-X. He, The multiple Riordan group and the multiple Riordan type arrays, arXiv:2504.04049[math.CO] 17 Apr 2025.

\bibitem{He19}
T.-X. He, $A$-sequences, $Z$-sequences, and $B$-sequences of Riordan matrices, {\it Discrete Math.} 343 (2020), no. 3, 111718, 18 pp.

\bibitem{He18}
T.-X. He, Sequence characterizations of double Riordan arrays and their compressions, {\it Linear Algebra Appl.} 549 (2018), 176--202.

\bibitem{He_Sha}
T.-X. He, L. Shapiro, Palindromes and pseudo-involution multiplication, Linear Algebra Appl. 593 (2020), 1-17.

\bibitem{Ki}
M. Kida, On the involutions of the Riordan group, Funct. Approximatio, Comment. Math. 54, no.1 (2016), 19-23.


\bibitem{Pet} P. Petrullo, An alternative presentation of the $m$-tuple Riordan group, Linear Algebra Appl. 740 (2026), 173-182.

\bibitem{PS}
D. Phulara and L. Shapiro, Constructing pseudo-involutions in the Riordan group, {\it J. Integer Seq.} 20 (2017), no. 4, Art. 17.4.7, 15 pp.

\bibitem{Rei} L. Reich, Families of commuting formal power series, semicanonical forms and iterative roots, Ann. Math. Silesianae 8 (1994), 189-201.

\bibitem{SGWW}
L.W. Shapiro, S. Getu, W.-J. Woan, L.C. Woodson, The Riordan group, {\it Discrete Appl. Math.} 34, no.1-3 (1991), 229-239.

\bibitem{SSBCHW}
L.W. Shapiro, R. Sprugnoli, P. Barry, G.-S. Cheon, T.-X. He, D. Merlini, W. Wang, The Riordan Group and Applications, Springer, 2022.

\bibitem{Sl} R. Slowik, Remarks on a representation and isomorphisms of the multiple Riordan group, submitted.

\bibitem{Sm}
Ch.G. Small, Functional equations and how to solve them, Problem Books in Mathematics, New York, NY, Springer, 2007.

\bibitem{thi} P. Thijsse, Upper triangular similarity of upper triangular similarity of upper triangular matrices, Linear Algebra Appl. 260 (1997), 119--149.
\end{thebibliography}
\end{document}